\documentclass[11pt]{article}

\usepackage{pdfsync}

\usepackage{a4wide}
\usepackage{amsmath,amssymb}
\usepackage{amsfonts}
\usepackage[utf8]{inputenc}
\usepackage[english]{babel}
\usepackage{color}
\usepackage{hyperref}
\usepackage{enumerate}
\usepackage{graphicx}
\usepackage[all]{xy}
\usepackage{amsthm}
\usepackage{xkeyval,calc,listings, fp}
\usepackage{CJKutf8}
\usepackage{bm}
\usepackage{wrapfig}
\usepackage{caption}
\usepackage[normalem]{ulem}
\usepackage[colorinlistoftodos]{todonotes}
\usepackage{cleveref}
\usepackage{authblk}

\newtheorem{theorem}{Theorem}
\newtheorem{corollary}[theorem]{Corollary}
\newtheorem{lemma}{Lemma}
\newtheorem{example}{Example}%
\newtheorem{remark}{Remark}%
\newtheorem{definition}{Definition}%

\newcommand{\reals}{\mathbb{R}}

\newcommand{\cof}[1]{s_{#1}}
\newcommand{\bef}[2]{\beta^{#1}_{#2}}
\newcommand{\tF}{\mathcal{F}}
\newcommand{\Ric}{\mathrm{Ric}}

\newcommand{\A}{\mathcal{A}}
\newcommand{\U}{\mathcal{U}}
\newcommand{\J}{J}
\newcommand{\e}{\mathrm{e}}
\newcommand{\V}{\mathcal{V}}
\newcommand{\D}{\mathrm{D}}
\newcommand{\R}{\mathcal{R}}

\newcommand{\tr}{\operatorname{tr}}
\newcommand{\Ent}{\operatorname{Ent}}

\newcommand{\supp}{\operatorname{supp}\,}
\title{Rigidity of the Borell-Brascamp-Lieb Inequality. II}
\author[1]{Rongkai Zhang}
\author[2]{Zisu Zhao}

\affil[1]{Graduate School of Science, The University of Osaka \authorcr \texttt{email: u284872k@ecs.osaka-u.ac.jp}}
\affil[2]{Institute of Mathematics, Academy of Mathematics and Systems Science, Chinese Academy of Sciences \authorcr \texttt{email: zhaozisumath@amss.ac.cn}}

\begin{document}

\maketitle

\begin{abstract}
    In this paper we discuss some results regarding the rigidity of the Borell-Brascamp-Lieb inequality and the Brunn-Minkowski inequality on weighted Riemannian manifolds and Finsler manifolds. On weighted Riemannian manifolds, we establish theorems of rigidity on curvature and measure of the Borell-Brascamp-Lieb inequality on such spaces with infinite and negative effective dimensions, extending the curvature and measure rigidity theorem by the first author in \cite{ZhangRongkai2026Rigidity}. On Finsler manifolds, we prove analogous rigidity results of the Finsler Borell-Brascamp-Lieb inequality for finite, infinite and negative effective dimensions, allowing arbitrary positive smooth reference measure without assuming that the $S$-curvaure vanishes, generalising the rigidity result of this inequality on Finsler manifolds by Balogh and Krist\'aly in \cite{BaloghZoltanM.2018EiBi}. We also present and discuss some rigidity results of the Brunn-Minkowski inequality on weighted Riemannian and Finsler manifolds.
\end{abstract}

\tableofcontents

\section{Introduction}
Interpolation inequalities of the Borell-Brascamp-Lieb or the Brunn-Minkowski type play a fundamental role in the interaction between geometry and analysis. Cordero-Erausquin, McCann and Schmuckenschl\"ager \cite{Cordero-ErausquinDario2001ARii} showed the interpolation inequality on Riemannian manifolds, via the connection between the Jacobian of the optimal transport map and the Ricci curvature. This point of view was subsequently incorporated into the theory of Curvature-Dimension condition by Lott, Sturm and Villani, as described in \cite{SturmKarl-Theodor2006OtgoI} \cite{STURMKarl-Theodor2006Otgo} and \cite{LottJohn2009Rcfm}. In the Finsler setting, Ohta in \cite{OhtaShin-ichi2009Fii} and \cite{Ohta_2014} established the corresponding interpolation inequalities for general measures and showed that the weighted Finsler Ricci curvature bounded below is an appropriate infinitesimal description of the curvature-dimension condition. 

A natural question follows is what additional geometric information of the space can be derived when equality is attained in such inequalities. Balogh-Krist\'aly in \cite{BaloghZoltanM.2018EiBi} proved rigidity theorems of the Borell-Brascamp-Lieb inequality and the Brunn-Minkowski inequality on unweighted Riemannian manifolds with a lower bound on Ricci curvature, that the Borell-Brascamp-Lieb inequality attains equality only if the sectional curvatures along relevant geodesics of optimal transport are constant. On weighted Riemannian manifolds, in addition to the curvature rigidity, we have also control on the behaviour of weight along the transport geodesics. In \cite{ZhangRongkai2026Rigidity}, the first author considered the rigidity problem on weighted Riemannian manifolds $(M,g,m)$ of dimension $n$ satisfying the condition $\Ric_{N} \geq K$ for $n < N < \infty$. 

On the other hand, due to Ohta's Finsler interpolation theorem in \cite{OhtaShin-ichi2009Fii}, one could already prove the Borell-Brascamp-Lieb inequality on a forward complete Finsler manifold equipped with an arbitrary positive smooth measure, and relates the inequality to the weighted Finsler Ricci curvature. In \cite{BaloghZoltanM.2018EiBi}, Balogh and Krist\'aly formulated a Finsler rigidity result for the distinguished Finsler measure under a vanishing mean-covariation assumption, that equality forces the flag curvatures containing the transport direction to attain the corresponding model value. 

In this work, we extend the previous rigidity results to weighted Riemannian manifolds and weighted Finsler manifolds. In the first part of the paper, we consider the rigidity results on weighted Riemannian manifolds with $\Ric_{N} \geq K$ with the effective dimension $N$ being negative or infinity. We handle the rigidity problem with infinite effective dimension through the defining displacement log-concavity property; and for negative effective dimension, our discussions follow the framework as constructed in \cite{OHTAShin-ichi2018Ndai}, which are also discussed in works including \cite{OhtaShin-ichi2016(Nat}, \cite{MaiCongHung2019Rfti}, \cite{MagnaboscoMattia2023Omal} and \cite{Magnabosco_Rigoni_Sosa_2023Comm}. In the second part of the paper, we develop the weighted Finsler counterpart of the discussions in the first part. Whilst the rigidity theorem by Balogh-Krist\'aly in \cite{BaloghZoltanM.2018EiBi} was established under the assumption that the Finsler manifold having vanishing $S$-curvature, under which the distortion of the measure is already constant along geodesics, our development of the theory in the Finsler setting allows a general positive smooth reference measure and do not assume that its $S$-curvature vanishes, and the effective dimension $N$ being different from the manifold dimension $n$, taking values in $(-\infty,0) \cup [n,\infty]$. Therefore as the Riemannian rigidity theorem, our equality result also include two coupled aspects, rigidifying the flag curvature and at the same time determining the evolution of the weighted distortion.

We also apply the rigidity results of the Borell-Brascamp-Lieb inequality to that of its special case, the Brunn-Minkowski inequality, by picking the functions to be the scaled indicator functions supported on the relevant sets. On Riemannian manifolds, we establish the Brunn-Minkowski inequality under the conditions of infinity and negative effective dimension, which give similar conclusions to the rigidity theorems of the Borell-Brascamp-Lieb inequality. On Finsler manifolds with $\Ric_N \geq K$, we also establish rigidity results with the effective dimension $N$ being finitely positive, negative and infinite. Whilst we get similar conclusions when the effective dimension $N$ is finitely positive or negative for Riemannian and Finsler manifolds, in the infinite-dimensional cases the inequality takes a logarithmic form and involves the directed quadratic Wasserstein distance $W_2(\mu_{0}, \mu_{1})$ on Riemannian, or $W_{2,F}(\mu_{0}, \mu_{1})$ on Finsler (where $\mu_0$ and $\mu_1$ are the uniform measures on the two sets), equality then forces the weighted Ricci curvature attaining its lower bound, vanishing of transverse scalar or flag curvature, and an explicit quadratic evolution of the measure distortion.

Together with the previous work \cite{ZhangRongkai2026Rigidity} of the first author, this work gives a comprehensive rigidity theory for the Borell-Brascamp-Lieb and the Brunn-Minkowski inequalities, across spaces with finite positive, negative and infinity effective dimension. The main results of the paper are as follows. On weighted Riemannian manifolds, we establish rigidity theorem of the Borell-Brascamp-Lieb inequality with $\Ric_{\infty} \geq K$ as Theorem \ref{RigRiemInf}, with $\Ric_{N} \geq K$ for negative $N$ as Theorem \ref{negativeRigidity}. On Finsler manifolds, we have rigidity theorems with finite effective dimension as Theorem \ref{finslerBBLrigidity}, infinite effective dimension as Theorem \ref{infiniteFinslerBBLRigidity}, and with negative effective dimension as Theorem \ref{finslerBBLnegative}.

\subsection*{Acknowledgement}
The authors would like to express their deep gratitude to Prof. Shin-ichi Ohta for his guidance, suggestions and discussions.
The first author is supported by JST SPRING, Grant Number JPMJSP2138.

\subsection*{Use of AI}
Large Language Models, primarily ChatGPT(GPT-6, by OpenAI) were used during the preparation of this article to assist with language editing. The authors take full responsibility for the content of the manuscript.

\section{Preliminaries and Notations}

We first recall some basic facts from optimal transportation theory and lower bound on Ricci curvature on Riemannian and Finsler manifolds. 

In Section 3, we set $(M,g,m)$ to be a smooth weighted Riemannian manifold of dimension $n$, and $m=\e^{-\psi} \mathrm{vol}_g$, satisfying the condition $\Ric_{N} \geq K$, for $K \in \reals$ and effective dimension $N$ being infinite or negative. Recall that for any $v\in T_{x}M$, the $N$-weighted Ricci curvature $\Ric_{N}$ is defined to be
\begin{eqnarray*}
    \Ric_{N}(v) := \left\{ \begin{array}{cl}
        \Ric(v)+ \partial^2_v \psi - \frac{(\partial_v \psi)^2}{N-n} \quad & \mbox{for $N \in (-\infty,0) \cup (n,\infty)$},\\
        \Ric(v) + \partial^2_v \psi\quad & \mbox{for $N =\infty$},\\
        \Ric(v) \quad & \mbox{for $N=n$, $\partial_{v}\psi=0$}.
    \end{array}
    \right.
\end{eqnarray*}

In Sections 4 and 5, we consider a Finsler manifold $(M,F,m)$ also with $\Ric_{N} \geq K$, the Finsler analogue to the weighted Riemannian setting. We will give the precise definition of the tensor $\Ric_N$ on Finsler manifolds later on in Subsection \ref{subsec:weighted-finsler-ricci}.

We recall also the definition of the comparison functions $\bef{t}{K,N}$, modelling the infinitesimal volume growth on constant Ricci curvature model spaces, defined for $N<\infty$ as $$\bef{t}{K,N}(r) := \Big( \frac{\cof{K,N}(tr)}{t\cof{K,N}(r)} \Big)^{N-1},$$
where 
\begin{eqnarray*}
    \cof{K,N}(r) := \left\{ \begin{array}{cl}
        \sqrt{\frac{N-1}{K}} \sin \Big(r \sqrt{\frac{K}{N-1}}\Big) \quad & \mbox{if $K >0$ and $N \geq 0$},\\
        \sqrt{-\frac{N-1}{K}} \sinh \Big( r \sqrt{\frac{-K}{N-1}} \Big) \quad & \mbox{if $K<0$ and $N \geq 0$}, \\
        \sqrt{\frac{N-1}{-K}} \sinh \Big( r \sqrt{\frac{-K}{N-1}} \Big)  \quad & \mbox{if $K >0$ and $N < 0$}, \\
        \sqrt{\frac{N-1}{K}} \sin \Big( r \sqrt{\frac{K}{N-1}} \Big)  \quad & \mbox{if $K <0$ and $N < 0$}, \\
        r \quad & \mbox{if $K =0$},
    \end{array}
    \right.
\end{eqnarray*}
and for $N=\infty$, $\bef{t}{K,\infty}(r)=\e^{\frac{K}{6}(1-t^2)r^2}$.

\subsection{Optimal Transportation on Riemannian and Finsler manifolds}
Optimal transportation theory is closely associated with the analysis on weighted manifolds. We hereby recall a few basic notions and results of it. 

On a weighted, Riemannian or Finsler, manifold $(M,g,m)$ or $(M,F,m)$ with distance function $d$, denoting the space of Borel probability measures with finite second moment on $M$ to be $\mathcal{P}^2(M)$, given $\mu_0,\mu_1 \in \mathcal{P}^2(M)$ and a coupling of them $\pi \in \Pi(\mu_0,\mu_1) \subset \mathcal{P}^2(M \times M)$, the $L^2$-Wasserstein distance is defined as

\begin{definition}[Wasserstein distance]
The $L^2$-Wasserstein distance between the measures $\mu_0,\mu_1 \in \mathcal{P}^2(M)$ is defined to be
$$W_2(\mu_0,\mu_1) := \Big( \inf_{\pi \in \Pi(\mu_0,\mu_1)} \int_{M \times M} d^2(x,y) d\pi(x,y) \Big)^\frac{1}{2}.$$
We say that the metric space $(\mathcal{P}^2(M),W_2)$ is the $L^2$-Wasserstein space of $M$.
\end{definition} 

To differentiate the Wasserstein distance on Riemannian manifolds and Finsler manifolds, in this paper we will denote the Wasserstein distance with respect to Riemannian distance as $W_2$ in section 3, and that with respect to Finsler distance as $W_{2,F}$ in sections 4 and 5.

By Brenier-McCann theorem and its Finsler analogue (\cite{McCannR.J.2001Pfom} and \cite{OhtaShin-ichi2009Fii}), for an arbitrary pair of absolutely continuous measures $\mu_0, \mu_1 \in \mathcal{P}^2(M)$, there exists a unique optimal transference plan, a geodesic in the $L^2$-Wasserstein space of $M$, from $\mu_0$ to $\mu_1$ given by $\mu_t:= (\tF_t)_{\#}\mu_0$. On Riemannian manifolds, for $t \in [0,1]$, the measure $\mu_t$ is given by the push-forward of $\mu_0$ by the map $\tF_t: M \rightarrow M, \tF_t(x) = \exp_x(t \nabla \phi(x))$, for a $\frac{d^2}{2}$-convex function $\phi$. 

Taking the measure density $\rho_t$ of $\mu_t$ with respect to $m$, it is known that the Monge-Amp\`ere equation is satisfied by $\rho_t$:
\begin{equation} \label{MAE}
    \rho_0(x) = \rho_t(\tF_t(x)) \e^{\psi(x)-\psi \circ \tF_t(x)} \| D\tF_t(x) \| \text{ for } \mu_0 \text{-a.e. } x.
\end{equation}
For convenience of computation, throughout the paper we denote $\e^{\psi(x)-\psi \circ \tF_t(x)} \| D\tF_t(x) \|$ on Riemannian manifolds as in equation \eqref{MAE} to be the weighted Jacobian, $J^\psi_t(x)$, and we denote its analogue on Finsler manifolds to be $J^m_t := \e^{\Psi_{\gamma_x}(0)-\Psi_{\gamma_x}(t)} \det D\tF_t(x).$

It is also known that the value of the $N$-Ricci curvature being bounded from below is equivalent to displacement convexity conditions of the R\'enyi or relative entropies along the $W_2$-geodesic $\mu_t$, which is also used to describe the Curvature-Dimension condition on metric measure spaces, see works including \cite{ComparisonFinslerGeom}, \cite{Ohta_2014}, \cite{LottJohn2009Rcfm}, \cite{OhtaShin-ichi2009Fii} and \cite{STURMKarl-Theodor2006Otgo}. When the effective dimension $N<\infty$, $\Ric_N \geq K$ is equivalent to the following condition on the R\'enyi entropy $S_N(\mu_t):=-\int_M \rho^{1-\frac{1}{N}}dm$:
\begin{eqnarray}
    S_N(\mu_t) & \leq & -(1-t) \int_{M \times M } \bef{1-t}{K,N}(d(x,y))^{\frac{1}{N}} \rho_0^{-\frac{1}{N}}(x) d\pi(x,y) \nonumber \\
    && - t \int_{M \times M } \bef{t}{K,N}(d(x,y))^{\frac{1}{N}} \rho_1^{-\frac{1}{N}}(y) d\pi(x,y).
\end{eqnarray}
And when the effective dimension $N$ is infinity, we replace the R\'enyi entropy with the relative entropy $\Ent_m(\mu):= \int_m \rho \log \rho dm$, that $\Ric_\infty \geq K$ is equivalent to 
\begin{equation}
    \Ent_m (\mu_t) \leq (1-t) \Ent_m(\mu_0) + t \Ent_m(\mu_1) - \frac{K}{2}(1-t)tW_2(\mu_0,\mu_1)^2.
\end{equation}

\subsection{A brief review of Finsler Geometry} \label{subsec:Finsler_geom}

We recall the geometric notions in Finsler geometry that will be used in the rigidity arguments. Our notations for the Chern connection and curvature follow the standard conventions in \cite{Bao_Chern_Shen_Finsler,Shen_Lectures_Finsler}. We also refer to the treatment of Finsler interpolation inequalities in \cite{OhtaShin-ichi2009Fii}, where these notions are related to optimal transport and weighted Ricci curvature. Throughout this Subsection, $M$ is a connected smooth manifold of dimension $n\geq2$.

\subsection*{Finsler metrics and distance}\label{subsec:finsler-metrics}

A Finsler metric on $M$ is a function $F\colon TM\longrightarrow[0,\infty)$ that is smooth away from the zero section and satisfies $F_x(v)>0$ for $x \in M, v\neq0 \in T_xM$ and
\[
 F_x(\lambda v)=\lambda F_x(v),\qquad \lambda>0.
\]
In addition, $F$ is required to be strongly convex. More precisely, if $(x^i,v^i)$ are the coordinates induced on $TM$ by a local chart on $M$, the matrix
\[
 g_{ij}(x,v)=\frac12\frac{\partial^2F^2}{\partial v^i\partial v^j}(x,v)
\]
is positive definite for each $v\in T_xM\setminus\{0\}$. We write $g_v$ for the inner product on $T_xM$ represented by this matrix. Thus, for $u,w\in T_xM$,
\[
 g_v(u,w)=\left.\frac12\frac{\partial^2}{\partial s\,\partial t}
 F^2(v+su+tw)\right|_{s=t=0}.
\]
The positive homogeneity of $F$ gives
\[
 g_{\lambda v}=g_v,\qquad g_v(v,v)=F(v)^2,
 \qquad g_v(v,w)=\left.\frac12\frac{d}{dt}F^2(v+tw)\right|_{t=0}.
\]
Unlike a Riemannian metric, the inner product $g_v$ generally changes when the direction $v$ changes. This dependence is described by the Cartan tensor
\[
 C_v(u,w,z)=\left.\frac12\frac{d}{dt}g_{v+tz}(u,w)\right|_{t=0},
 \qquad C_{ijk}(x,v)=\frac12\frac{\partial g_{ij}}{\partial v^k}(x,v).
\]
The Cartan tensor is symmetric in its three arguments and satisfies $C_v(v,u,w)=0$. It vanishes for every nonzero $v$ precisely when $F$ comes from a Riemannian metric.

We do not require $F_x(v)=F_x(-v)$. For a smooth curve $\gamma\colon[a,b]\longrightarrow M$, its Finsler length is
\[
 L_F(\gamma)=\int_a^b F(\dot\gamma(t))\,dt,
\]
and the induced forward distance is
\[
 d_F(x,y)=\inf\bigl\{L_F(\gamma)\,\big|\,
        \gamma(a)=x,\ \gamma(b)=y\bigr\}.
\]
In general, $d_F(x,y)$ does not equal $d_F(y,x)$. We say that $(M,F)$ is forward complete if its geodesics extend indefinitely in the positive time direction. By the Finsler version of the Hopf-Rinow theorem, forward completeness implies that any two points can be joined by a forward length-minimizing geodesic. Note that when such a geodesic $\gamma\colon[0,1]\longrightarrow M$ has constant speed, one has
\[
 F(\dot\gamma(t))=d_F\bigl(\gamma(0),\gamma(1)\bigr).
\]

\subsection*{The Chern connection}\label{subsec:chern-connection}

In Finsler geometry, covariant differentiation is taken with respect to a nonzero reference direction. A natural choice of connection is the Chern connection, as it is torsion-free and preserves the fundamental tensor along geodesics. We describe its defining properties before discussing curvature.

Let $TM\setminus0$ denote the tangent bundle with its zero section removed, and let $\pi\colon TM\setminus0\longrightarrow M$ be the projection. 

First, we can define the spray coefficient $G^{i}:=\dfrac{1}{2}\gamma^{i}_{jk}y^{j}y^{k}$, here $\gamma^{i}_{jk}:=\dfrac{1}{2}g^{il}\left\{\dfrac{\partial g_{jl}}{\partial x_{k}}+\dfrac{\partial g_{kl}}{\partial x_{j}}-\dfrac{\partial g_{jk}}{\partial x_{l}}\right\}$ is the formal Christoffel symbol. Set
\[
 N^i_j(x,v)=\frac{\partial G^i}{\partial v^j}(x,v),\qquad
 \delta_j=\frac{\partial}{\partial x^j}-N^k_j\frac{\partial}{\partial v^k},
 \qquad \delta v^i=dv^i+N^i_j\,dx^j.
\]
The Chern connection is a connection on the pullback bundle $\pi^*TM$. In local coordinates its connection forms are
\[
 \omega^i_j=\Gamma^i_{jk}(x,v)\,dx^k.
\]
They are uniquely determined by the symmetry $\Gamma^i_{jk}=\Gamma^i_{kj}$ and the almost metric-compatibility relation
\[
 dg_{ij}-g_{kj}\omega^k_i-g_{ik}\omega^k_j
       =2C_{ijk}\,\delta v^k.
\]

Let $V$ be a nonvanishing vector field on an open set and let $X,Y$ be smooth vector fields on which. The covariant derivative of $Y$ along $X$, with $V$ as reference field, is
\[
 D_X^VY=\left(X^j\frac{\partial Y^i}{\partial x^j}
             +\Gamma^i_{jk}(x,V)X^jY^k\right)\frac{\partial}{\partial x^i}.
\]
If $V(t)$ and $Y(t)$ are vector fields along a smooth curve $\gamma$, the corresponding derivative along $\gamma$ is
\[
 D_t^VY=\left(\frac{dY^i}{dt}
        +\Gamma^i_{jk}(\gamma,V)\dot\gamma^jY^k\right)\frac{\partial}{\partial x^i}.
\]

In particular, a geodesic satisfies $D_t^{\dot\gamma}\dot\gamma=0$, and hence
\[
 \frac{d}{dt}g_{\dot\gamma}(X,Y)
   =g_{\dot\gamma}(D_t^{\dot\gamma}X,Y)
    +g_{\dot\gamma}(X,D_t^{\dot\gamma}Y).
\]
A vector field $Y$ is said to be Chern-parallel, if it is parallel along a geodesic with respect to the Chern connection, meaning that $D_t^{\dot\gamma} Y=0$. Such vector fields along a nonconstant geodesic have constant inner products with respect to $g_{\dot\gamma}$. 

\subsection*{Flag curvature and Ricci curvature}\label{subsec:finsler-curvature}

Let $x\in M$ and $v\in T_xM\setminus\{0\}$. The horizontal curvature of the Chern connection gives an endomorphism
\[
 \mathcal R_v\colon T_xM\longrightarrow T_xM,\qquad
 \mathcal R_v(w)=R^v(w,v)v.
\]
Here $R^v$ denotes the horizontal curvature tensor evaluated with reference direction $v$. In terms of the spray coefficients introduced above, $\mathcal R_v(w)=(\mathcal R_v)^i{}_jw^j\partial/\partial x^i$, where
\[
 (\mathcal R_v)^i{}_j=2\frac{\partial G^i}{\partial x^j}
  -v^k\frac{\partial^2G^i}{\partial x^k\partial v^j}
  +2G^k\frac{\partial^2G^i}{\partial v^k\partial v^j}
  -\frac{\partial G^i}{\partial v^k}\frac{\partial G^k}{\partial v^j}.
\]
We adopt the sign convention for which Jacobi fields along a nonconstant geodesic satisfy
\[
 D_t^{\dot\gamma}D_t^{\dot\gamma}J
                   +\mathcal R_{\dot\gamma}(J)=0.
\]

For a two-dimensional subspace $P\subset T_xM$ containing $v$, choose any $w\in P$ linearly independent of $v$. The flag curvature with flagpole $v$ and flag plane $P$ is defined by
\[
 K_F(v,P)=\frac{g_v(\mathcal R_v(w),w)}
 {g_v(v,v)g_v(w,w)-g_v(v,w)^2}.
\]
The expression does not depend on which complementary vector $w$ is chosen. Note that in contrast with sectional curvature, the flag curvature $K_F(v,P)$ may change when the flagpole is replaced by a different nonzero vector in the same plane. 

To define Ricci curvature, choose $e_1,\ldots,e_{n-1}\in T_xM$ so that
$e_1,\ldots,e_{n-1},v/F(v)$ is an orthonormal basis with respect to $g_v$. We set
\[
 \operatorname{Ric}(v)
   =\sum_{a=1}^{n-1}g_v\bigl(\mathcal R_v(e_a),e_a\bigr)
   =F(v)^2\sum_{a=1}^{n-1}K_F\bigl(v,\operatorname{span}\{v,e_a\}\bigr).
\]
As in the Riemannian case, the Finsler curvature also satisfies,
\[
 \operatorname{Ric}(\lambda v)=\lambda^2\operatorname{Ric}(v),\qquad\lambda>0.
\]

\subsection*{Weighted Ricci curvature}\label{subsec:weighted-finsler-ricci}

Let $m$ be a positive smooth measure on $M$. Since the Finsler metric does not determine a unique canonical volume form, the reference measure is retained as part of the geometric data. In a local chart write $dm=\sigma(x)\,dx^1\cdots dx^n$ with $\sigma>0$. For every nonzero $v\in T_xM$, define the distortion of $m$ relative to the inner product $g_v$ by
\[
 \Psi(x,v)=\log\frac{\sqrt{\det(g_{ij}(x,v))}}{\sigma(x)}.
\]
The right-hand side is independent of the chosen coordinates. Let $\gamma_v$ be the geodesic with $\dot\gamma_v(0)=v$ and put
\[
 \Psi_{\gamma_v}(t)=\Psi\bigl(\gamma_v(t),\dot\gamma_v(t)\bigr).
\]
In terms of the Riemannian volume density associated with the fundamental tensor in the direction $\dot\gamma_v(t)$, one may write, along the geodesic,
\[
 dm=e^{-\Psi_{\gamma_v}(t)}\,d\operatorname{vol}_{g_{\dot\gamma_v(t)}}.
\]
The first derivative $\Psi'_{\gamma_v}(0)$ is also called the $S$-curvature of $m$ in the direction $v$.

We therefore define the $N$-Ricci curvature on Finsler manifolds as below:
\begin{eqnarray*}
        \Ric_{N}(v) := \left\{ \begin{array}{cl}
        \Ric(v) + \partial^2_v \Psi_{\gamma_v} - \frac{(\partial_v \Psi_{\gamma_v})^2}{N-n} \quad & \mbox{for $N \in (-\infty,0) \cup (n,\infty)$},\\
        \Ric(v) + \partial^2_v \Psi_{\gamma_v} \quad & \mbox{for $N =\infty$},\\
        \Ric(v) \quad & \mbox{for $N=n$, $\partial_{v}\Psi_{\gamma_v}(x)=0$}.
    \end{array}
    \right.
\end{eqnarray*}

\section{Rigidity on Riemannian manifolds}

In this section, we discuss the rigidity of the Borell-Brascamp-Lieb and Brunn-Minkowski inequality on weighted Riemannian manifolds with $\Ric_{\infty} \geq K$ or $\Ric_{N} \geq K$ for $N<0$.

\subsection{Rigidity with infinite effective dimension}
We firstly discuss the rigidity of the Borell-Brascamp-Lieb inequality on weighted Riemannian manifolds satisfying the condition of $\Ric_\infty \geq K$. On such spaces, the Borell-Brascamp-Lieb inequality takes the form 
\begin{theorem} \label{BBLonWRMinf}
    Let $f_0,f_1,h \geq 0$ be functions on a weighted Riemannian manifold $(M,g,m)$ satisfying $\Ric_{\infty} \geq Kg$. Assume that for Borel subsets $A,B \subset M$, $\int_A f_0 dm = \int_B f_1 dm = 1$ and for some $t \in (0,1)$,
    \begin{equation}\label{BBLcondinf_Riem}
        \log h(z)^{-1} \leq (1-t) \log \Big[ \bef{1-t}{K,\infty}(d(x,y))f_0(x)^{-1} \Big]  + t \log \Big[ \bef{t}{K,\infty}(d(x,y))f_1(y)^{-1} \Big]
    \end{equation}
    for all $(x,y) \in A \times B, z \in Z_t(x,y)$, where 
    $$Z_t(x,y) := \{ z \in M | d(x,z) = td(x,y),d(z,y)=(1-t)d(x,y)\}$$
    is the set of $t$-intermediate points between $x$ and $y$. Then $\int_M h dm \geq 1$.
\end{theorem}

The proof of Theorem 1 follows from the same argument as the proof of the main theorem of \cite{Cordero-ErausquinDario2001ARii}, which can also be seen in papers including \cite{BaloghZoltanM.2018EiBi}, \cite{BacherKathrin2010OBIo} and \cite{ZhangRongkai2026Rigidity}, but replacing the finite-dimensional interpolation inequalities with the following logarithmic interpolation inequality of the weighted Jacobian. For later use, we hereby present a proof of the interpolation inequality and also a brief proof of Theorem \ref{BBLonWRMinf}.

\begin{lemma} \label{Jineqinflemma}
     On a weighted Riemannian manifold satisfying $\Ric_{\infty} \geq K$, along a geodesic $\tF_t(x)$ corresponding to the optimal transportation from the measure $\mu_0$ to $\mu_1$, the weighted Jacobian $J^\psi_t(x)$ defined at the end of Subsection 2.1, satisfies the interpolation inequality \begin{equation} \label{Jineqinf}
    \log \J_t^\psi \geq (1-t) \log \Big[ \bef{1-t}{K,\infty}(r_x) \J_0^\psi \Big] + t \log \Big[ \bef{t}{K,\infty}(r_x)\J_1^\psi \Big] = (1-t) \log J^\psi_0 + t \log J^\psi_1 + t(1-t)\frac{Kr_x^2}{2}
\end{equation}
where $r_x=d(x,\tF_1(x))$.
\end{lemma}
\begin{proof}
This inequality can be considered as the limit of the finite-dimensional interpolation inequality found in, for instance, \cite{STURMKarl-Theodor2006Otgo} or \cite{ZhangRongkai2026Rigidity} as $N \rightarrow \infty$, but it can also be shown directly. 

    We fix $x \in \mathrm{supp} \mu_0$ on $M$, and consider the geodesic $$\gamma_x(t): [0,1] \rightarrow M, t \mapsto \tF_{t}(x)$$ representing the path of transport starting from $x$. 

    It suffices to prove \eqref{Jineqinf} for nonconstant $\gamma_x$, as when $\gamma_x(t)$ is constant, inequality \eqref{Jineqinf} is trivial as $J_t^\psi(x) = 1$ identically.

    As in the argument for finite $N$ in for instance \cite{ZhangRongkai2026Rigidity}, along $\gamma_x$ we define Jacobi fields $J_i(t):= \frac{\partial}{\partial s} \exp_x (t(\nabla \phi(x) + s e^i))$ for $i=2,...,n$ for an orthonormal frame $\{e^i\}_{i=1}^n$ with $e^1:= \frac{\nabla \phi(x)}{\| \nabla \phi(x) \|}$. Taking the differential map as $\A_t(x) := \D\tF_t(x): T_xM \rightarrow T_{\tF_t(x)}M$, where $D_t$ denotes covariant differentiation along $\gamma_x$, namely $D_t=\nabla_{\gamma'_x(t)}$ and the operator $\U(t)$ such that $\U(t)\A_t = \D_t\A_t$, we know that $\U(t)$ and $\A_t$ satisfy the Riccati equation $$\U' + \U^2 + R\A_t^{-1}=0$$ with the initial condition $\A_0=\mathrm{Id}$ and $\D_t\A_t|_{t=0} = -\mathrm{Hess} \phi$, see page 142 of \cite{STURMKarl-Theodor2006Otgo}. 

    Letting $y_t := \mathrm{log}J_t$ where $J_t:= \mathrm{det}\A_t = \|\D\tF_t(x)\|$, $y^\psi_t:= \mathrm{log}J^\psi_t = \psi(x) -\psi \circ \tF_t(x) + y_t$, we have
\begin{eqnarray} \label{keyineqinf}
    (y^\psi_t)'' = y'' - (\psi \circ \tF_t)'' &=& -\Ric(\gamma_x') - \mathrm{tr}(\U^2) - \mathrm{Hess}_\psi(\gamma_x',\gamma_x') \nonumber \\ 
    & \leq & -\Ric_{\infty}(\gamma_x') - \frac{1}{n}\Big(\sum_{i=1}^{n}\U_{ii}\Big)^2 \nonumber \\
    & \leq & -Kr_x^2.
\end{eqnarray}

It follows that 
$$(\log J^\psi_t)'' = (y^\psi_t)'' \leq - Kr_x^2,$$
which implies
\begin{eqnarray*}
    \log J^\psi_t &\geq& (1-t) \log J^\psi_0 + t \log J^\psi_1 + \frac{1}{2}Kr_x^2 t(1-t) \\
    & = & (1-t) \log J^\psi_0 + t \log J^\psi_1 + (1-t) \Big[ \frac{Kr_x^2}{6}(1-(1-t)^2) \Big] + t \Big[\frac{Kr_x^2}{6}(1-t^2)\Big]\\
    &=& (1-t) \log \Big[ \bef{1-t}{K,\infty}(r_x) \J_0^\psi \Big] + t \log \Big[ \bef{t}{K,\infty}(r_x)\J_1^\psi \Big].
\end{eqnarray*}
\end{proof}

Given Lemma \ref{Jineqinflemma}, Theorem \ref{BBLonWRMinf} follows as below

\begin{proof}[Proof of Theorem \ref{BBLonWRMinf}]
    We consider the $L^2$-optimal transportation from the measure $\mu_0 := f_0 m$ to the measure $\mu_1 := f_1 m$ given by the map $\tF_t(x)$. By Lemma \ref{Jineqinflemma}, we have that the differential of the map $\tF_t(x)$, or the weighted Jacobian, satisfies inequality \eqref{Jineqinf}, with $J_0^\psi = 1$ and $J_1^\psi = \frac{f_0}{f_1 \circ \tF_1}$:
    \begin{equation} \label{ineqinProof_of_Thm_1}
        \log \J_t^\psi \geq (1-t) \log[\bef{1-t}{K,\infty}(r_x)] + t \log \Big[ \bef{t}{K,\infty}(r_x) \frac{f_0}{f_1 \circ \tF_1} \Big]
    \end{equation}

    Comparing inequalities \eqref{BBLcondinf_Riem} and \eqref{ineqinProof_of_Thm_1}, together with the Monge-Amp\`ere equation, we have that for a.e. $x \in M$, $h\circ \tF_t \geq \rho_t \circ \tF_t$, and integrating gives the conclusion of the theorem: 
    \begin{eqnarray*}
        \int_M h dm &\geq& \int_{\tF_t(A)}h dm \geq \int_M \mathbf{1}_{\tF_t(A)} \rho_t dm\\
        && = \int_A \mathbf{1}_{\tF_t(A)} \circ \tF_t(x) \cdot \rho_t \circ \tF_t(x) J^\psi_t dm = \int_A \mathbf{1}_{\tF_t(A)}(\tF_t(x)) d\mu_0 \\
        && = 1.
    \end{eqnarray*}
\end{proof}

We are now ready to state and prove the first main theorem:

\begin{theorem}[Rigidity of the Riemannian Borell-Brascamp-Lieb inequality, infinite dimension] \label{RigRiemInf}
    Equality of the Borell-Brascamp-Lieb inequality on weighted Riemannian manifolds with $\Ric_{\infty}\geq K$ implies that all sectional curvatures along the geodesic $\gamma_x(t)$ are identically $0$, and the measure behaves along $\gamma_x$ in the following ways, depending on the curvature bound $K$:
    \begin{enumerate}
    \item When $K>0$, the measure behaves as a Gaussian-type decay with exponential decay along the geodesic $\gamma_x(t)$;
    \item When $K=0$, the measure decays exponentially along $\gamma_x(t)$;
    \item When $K<0$, the measure behaves as $e^{-\psi \circ \tF_t(x)} = C_1 \exp \Big[ -(\frac{Kr_x^2}{2}t^2 + C_0t) \Big]$ along the geodesic $\gamma_x(t)$.
\end{enumerate}
\end{theorem}
\begin{proof}
    Assume that for some $t_0 \in (0,1)$ the Borell-Brascamp-Lieb inequality attains equality. Similar to the case when $N$ is finite in \cite{ZhangRongkai2026Rigidity}, if equality of inequality \eqref{Jineqinf} is attained at some $t_0 \in (0,1)$, due to the concavity of $J^\psi_t$, we have that the inequality attains equality for all $t \in [0,1]$ and that $\Ric_{\infty}=K$ along the geodesic $\gamma_x$. 

    We also have that by squeezing, inequalities \eqref{keyineqinf} attain equality for all $t\in[0,1]$. Equality of the inequality \eqref{keyineqinf} together with the fact that $\Ric_\infty = K$ implies that the matrix $\U$ is the zero matrix, which by the Riccati equation gives the result that the sectional curvatures along the geodesic $\gamma_x$ are all identically $0$, and thus the unweighted Ricci curvature $\Ric(\gamma_x')=0$.

    Thus, substituting $\Ric(\gamma_x')=0$ into the expression $\Ric_{\infty} $ we get that the weight satisfies the ODE along the geodesic of optimal transport $\gamma_x(t)$:
\begin{equation}
    \mathrm{Hess}_\psi(\gamma_x',\gamma_x') = Kr_x^2
\end{equation}
or equivalently $\frac{d^2}{dt^2} \psi \circ \tF_t(x) = K r_x^2$, which gives $$e^{-\psi \circ \tF_t(x)} = C_1 \exp \Big[ -(\frac{Kr_x^2}{2}t^2 + C_0t) \Big],$$where $C_1=\e^{-\psi(x)}$ and $C_0 = -\frac{\partial_{\gamma_x'(0)}\e^{-\psi(x)}}{C_1}$.
\end{proof}

\subsection*{The logarithmic Brunn-Minkowski inequality}

For Borel subsets $A,B\subset M$ of positive and finite measure, and $Z_t(A,B)$ the $t$-intermediate set of $A$ and $B$, the Brunn-Minkowski inequality compares the mass of $Z_t(A,B)$ with the weighted mean of the mass of $A$ and $B$. The Brunn-Minkowski inequality is closely related to the Borell-Brascamp-Lieb inequality.

\begin{theorem}[Logarithmic Riemannian Brunn-Minkowski inequality]
\label{thm:infiniteRiemBM}
    Suppose that on a weighted Riemannian manifold $(M,g,m)$
    \[
        \Ric_{\infty}\geq K g.
    \]
    And let $A,B\subset M$ be bounded Borel subsets
    satisfying
    \[
        m(A),m(B)>0.
    \]
    Put
    \[
        \mu_0
        :=
        \frac{\mathbf 1_A}{m(A)}m,
        \qquad
        \mu_1
        :=
        \frac{\mathbf 1_B}{m(B)}m.
    \]
    Then, for every $t\in(0,1)$,
    \begin{equation} \label{logBMRiem}
        \log m\bigl(Z_t(A,B)\bigr)
        \geq
        (1-t)\log m(A)
        +
        t\log m(B)
        +
        \frac{K}{2}t(1-t)
        W_2^2(\mu_0,\mu_1)
    \end{equation}
\end{theorem}

This inequality can be proved directly from the displacement convexity of entropy due to the curvature-dimension condition, giving a stronger result than being considered as a special case of the Borell-Brascamp-Lieb inequality. Later in Section \ref{FinslerlogBM}, we will show the proof of the inequality on Finsler manifold \eqref{logBMRiem} in detail following Section 18.3 of \cite{ComparisonFinslerGeom}, via the relative entropy, together with the rigidity theorem of the inequality. Here we state the Riemannian specialization of the rigidity theorem for convenience.

\begin{theorem}[Rigidity of the logarithmic Riemannian Brunn-Minkowski inequality] \label{RiemlogBMRig} 
Suppose that equality of the inequality \eqref{logBMRiem} is attained at some $t_0$. Setting $\mu_t := (\tF_t)_\#\mu_0 = \rho_t m$, $\gamma_x(t) := \tF_t(x)$ and $r_x:= d(x,\tF_1(x))$, the following hold:
\begin{enumerate}
    \item The intermediate measure at $t=t_0$ is the normalised uniform measure of the intermediate set, up to a set of $m$-measure $0$:
    $$\mu_{t_0} = \frac{\mathbf{1}_{Z_{t_0}(A,B)}}{m(Z_{t_0}(A,B))}m$$
    \item For $\mu_0$-a.e. $x \in A$ and every $t \in (0,1)$, $\Ric_{\infty}(\gamma_x'(t)=K$.
    \item All sectional curvatures along the geodesic $\gamma_x$ equal $0$ identically.
    \item Along the geodesic $\gamma_x$, the measure behaves as 
    $$e^{-\psi \circ \tF_t(x)} = C_1 \exp \Big[ -\big( \frac{Kr_x^2}{2}t^2 + C_0t \big) \Big]$$
    where $C_1$ and $C_0$ are the constants defined in the proof of Theorem \ref{RigRiemInf}.
\end{enumerate}

\end{theorem}

\subsection{Rigidity with negative effective dimension}

Here we follow the constructions and computations as in \cite{OhtaShin-ichi2016(Nat} on weighted Riemannian manifolds with a lower Ricci bound with negative effective dimension. We consider a weighted Riemannian manifold $(M,g,m)$ on which $\Ric_{N} \geq K$. On such spaces, the interpolation inequality along optimal transportation establishes the displacement \textit{concavity} property of the weighted Jacobian.
\begin{equation} \label{intpolneg}
    (J^\psi_t(x))^\frac{1}{N} \leq (1-t)\bef{1-t}{K,N}(d(x,\tF_1(x)))^\frac{1}{N} + t \bef{t}{K,N}(d(x,\tF_1(x)))^\frac{1}{N} J^\psi_1(x)
\end{equation}
A proof of inequality \eqref{intpolneg} can be seen in the proof of Theorem 4.10 of \cite{OhtaShin-ichi2016(Nat}. Here we give a summarisation of that proof, for later use:
\begin{lemma} 
    On a weighted Riemannian manifold satisfying $Ric_{N} \geq K$, where $N<0$, inequality \eqref{intpolneg} holds. 
\end{lemma}
\begin{proof}
    With the same setup as in the case of $N$ being finite and positive, we set $\gamma_x(t):= \tF_t(x)$, $r_x:=\|\gamma_x'\|$ and denote $J_t:=\det \A_t = \| \D \tF_t(x) \|$, $y_t:= \log \J_t$ and $y_t^\psi := \log \J_t^\psi$. 

    Moreover, define the operator $\U(t)$ such that $\U(t) \A_t := \D_t \A_t$, with a matrix expression with entries $\U_{ij} :=g(e^i_t,\U(t)e^j_t)$, where $\left\{e^i_t\right\}_{i=1}^{n}$ is an orthonormal frame with $e_t^1 := \frac{\gamma_x'(t)}{\|\gamma_x'(t)\|}$at $\gamma_x(t)$. We set $\lambda_t = 1 + \int_{0}^{t}\U_{11}(s)ds$, and $f(t) = \exp(\lambda_t)$. 
    
    We define $\alpha_t := y_t - \lambda_t$, and deduce from $y' = \mathrm{tr} \U(t)$ the estimate that $\alpha '' \leq -\Ric(\gamma_x') - \frac{(\alpha')^2}{n-1}$. Setting 
    $$h(t):= \e^{\frac{\alpha}{n-1}}, \quad h_1(t):= \e^{-\frac{\psi \circ \gamma_x(t)}{N-n}}, \quad u:= h_1^\frac{N-n}{N-1}h^\frac{n-1}{N-1}$$
    in the same way as \cite{OhtaShin-ichi2016(Nat}, we compute:
    \begin{equation*}
        u' = \frac{N-n}{N-1}\frac{h_1'}{h_1}u + \frac{n-1}{N-1}u\frac{h'}{h},
    \end{equation*}
    and hence
    \begin{eqnarray} \label{keyineqneg}
        u'' u^{-1} &\geq & \frac{n-1}{N-1}\frac{h''}{h} + \frac{N-n}{N-1}\frac{h_1''}{h_1} \geq -\frac{1}{N-1}\Ric_N(\gamma_x').
    \end{eqnarray}
    This implies that the function $\frac{u(t) - \cof{K,N}'(tr_x)u(0)}{\cof{K,N}(tr_x)}$ is non-decreasing in $t$, thus 
    $$u(t) \leq \frac{\cof{K,N}((1-t)r_x)}{\cof{K,N}(r_x)} u(0) + \frac{\cof{K,N}(tr_x)}{\cof{K,N}(r_x)} u(1). $$

    On the other hand, we have that $e^{\lambda_t}$ is concave in $t$, and thus by the reverse H{\"o}lder inequality, we conclude the interpolation inequality \eqref{intpolneg}.
\end{proof}

We therefore have, by the same proof with the case of $N$ being positive, the following form of the Borell-Brascamp-Lieb inequality in this setting.
\begin{theorem} \label{BBLonWRM_Nneg}
    Let $f_0,f_1,h \geq 0$ be functions on a weighted Riemannian manifold $(M,g,m)$ satisfying $\Ric_{N} \geq K$ where $N$ is negative. Assume that for Borel subsets $A,B \subset M$, $\int_A f_0 dm = \int_B f_1 dm = 1$ and for some $t \in (0,1)$,
    $$h(z)^{-\frac{1}{N}} \geq (1-t) \bef{1-t}{K,N}(d(x,y))^\frac{1}{N}f_0(x)^{-\frac{1}{N}} + t \bef{t}{K,N}(d(x,y))^\frac{1}{N} f_1(y)^{-\frac{1}{N}}$$ 
    for $z \in Z_t(x,y)$, then $\int_M h dm \geq 1$.
\end{theorem}

Analysing the equality case of the preceding inequality gives the following rigidity theorem: 
\begin{theorem}[Rigidity of the Riemannian Borell-Brascamp-Lieb inequality, negative dimension]\label{negativeRigidity}
    Equality of the Borell-Brascamp-Lieb inequality on weighted Riemannian manifolds with $\Ric_{N}\geq K$ with $N<0$ implies that all sectional curvatures along the geodesic $\gamma_x(t)$ are identically $\frac{K}{N-1}$; and the measure behaves according to the parameter $K$:
    \begin{enumerate}
    \item When $K>0$, the measure behaves as the $(N-n)$-power of a linear combination of hyperbolic functions along the geodesic $\gamma_x(t)$;
    \item When $K=0$, the measure behaves as the $(N-n)$-power of a linear function along the curve $\gamma_x(t)$;
    \item  When $K<0$, the measure behaves as the $(N-n)$-power of a linear combination of trigonometric functions along the geodesic $\gamma_x(t)$.
\end{enumerate}
\end{theorem}

\begin{proof}
    When equality of the Borell-Brascamp-Lieb inequality is attained for some $t = t_0 \in (0,1)$, then by the same squeezing and ODE-comparison argument as in the case when $N\in [n,\infty)$, equality holds in inequality \eqref{intpolneg}, and $\Ric_{N} = K$ along $\gamma_x(t)$ for all $t \in [0,1]$. We can therefore draw the same conclusion on the operator $\U(t)$, that its lower block, $\V := (\U_{ij})_{i,j = 2,...,n}$ is a scalar multiple of the identity, $\V = \xi(t) \mathrm{Id}_{n-1}$.

Equality in \eqref{intpolneg} implies equality in \eqref{keyineqneg}, which happens only if $\frac{h'}{h} = \frac{h_1'}{h_1}$, and holds only if $$\frac{-\partial_{\gamma_x'}\psi}{y'-\lambda'} = \frac{N-n}{n-1}.$$
Thus having $\alpha' = y' - \lambda' = \mathrm{tr}\V = (n-1) \xi(t)$, we have $-\partial_{\gamma_x'}\psi = (N-n)\xi(t)$. Thus, when 
$$\alpha '' = -\Ric(\gamma_x') - \frac{(\alpha')^2}{n-1} $$
we have $(N-1)\xi'(t) = \alpha'' - \mathrm{Hess}_\psi(\gamma_x',\gamma_x') = -\Ric_N - (N-1) \xi^2(t)$, which yields
$$ \xi'(t) + \xi^2(t) = -\frac{Kr_x^2}{N-1},$$
implying that the sectional curvatures along the geodesic $\gamma_x(t)$ are identically $\frac{K}{N-1}$ by the Riccati equation.

To determine the behaviour of the measure along geodesic of transport, we plug in the condition of $\Ric(\gamma_x') = \frac{n-1}{N-1}Kr_x^2$ into the equation $\Ric_N = Kr_x^2$, and obtain the differential equation 
$$\frac{d^2}{dt^2}\psi \circ \gamma_x (t) - \frac{1}{N-n} \Big[\frac{d}{dt}(\psi \circ \gamma_x (t))\Big]^2 = \frac{N-n}{N-1}Kr_x^2.$$

This implies that $e^{-\psi \circ \gamma_x(t)}$ satisfies the differential equation
$$\frac{d^2}{d t^2} e^\frac{-\psi \circ \gamma_x(t)}{N-n} = -\frac{Kr_x^2}{N-1} e^\frac{-\psi \circ \gamma_x(t)}{N-n},$$
which gives the solution
\begin{eqnarray*}
    e^{-\psi \circ \tF_t(x)} = \left\{ \begin{array}{cl}
        \Big[ C_0\sqrt{\frac{1-N}{K}}\sinh\Big( \sqrt{\frac{K}{1-N}}r_xt\Big) + C_1 \cosh \Big(\sqrt{\frac{K}{1-N}}r_xt\Big) \Big]^{N-n} \quad & \mbox{when $K>0$,}\\
        (C_0r_xt+C_1)^{N-n} \quad & \mbox{when $K=0$,}\\
        \Big[ C_0 \sqrt{\frac{1-N}{-K}}\sin\Big(\sqrt{\frac{-K}{1-N}}r_xt\Big) + C_1 \cos\Big(\sqrt{\frac{-K}{1-N}}r_xt\Big) \Big]^{N-n} \quad & \mbox{when $K<0$}
    \end{array}
    \right.
\end{eqnarray*}
where $C_0$ and $C_1$ are constants determined by the initial values $e^{-\psi(x)}$ and $\partial_{\gamma_x'(0)}e^{-\psi(x)}$
\begin{eqnarray*}
    C_0 = \frac{-\partial_{\gamma_x'(0)}\psi(x)}{(N-n)r_x}e^\frac{-\psi(x)}{N-n}\text{, }C_1 = e^\frac{-\psi(x)}{N-n}.
\end{eqnarray*}
\end{proof}

\subsection*{The Brunn-Minkowski inequality with negative effective dimension}

On weighted Riemannian manifolds with negative effective dimension, the Brunn-Minkowski inequality takes a form closer to the version on spaces with finite, positive effective dimension. Indeed, working similarly as in the previous situation of infinite effective dimension, choosing the functions $f_0,f_1,h$ in the Borell-Brascamp-Lieb inequality to be indicator functions on the sets $A,B$ and $Z_t(A,B)$, the following theorem can be derived as a special case of Theorem \ref{BBLonWRM_Nneg}.

\begin{theorem}
\label{negativeRiemBM}
Let $N<0$ and suppose that $\Ric_{N}\geq K$, for Borel subsets $A,B\subset M$ of positive and finite measure, then for all $t \in (0,1)$,
\begin{equation} \label{negBMRiem}
    m\bigl(Z_t(A,B)\bigr)^{\frac1N}
    \leq
    (1-t)
    \sup_{x\in A, y\in B}\beta^{1-t}_{K,N}(d(x,y))^{\frac1N}
    m(A)^{\frac1N}
    +
    t
    \sup_{x\in A, y\in B}\beta^t_{K,N}(d(x,y))^{\frac1N}
    m(B)^{\frac1N}.
\end{equation}

\end{theorem}

A similar rigidity statement holds in this setting. We conclude, due to the rigidity theorem of the Borell-Brascamp-Lieb inequality with negative effective dimension, the rigidity theorem below.

\begin{theorem}[Rigidity of Riemannian Brunn-Minkowski inequality, negative dimension] \label{RiemnegBMRig} 
Suppose that equality of the inequality \eqref{negBMRiem} is attained. Setting $\mu_t := (\tF_t)_\#\mu_0 = \rho_t m$, $\gamma_x(t) := \tF_t(x)$ and $r_x:= d(x,\tF_1(x))$, we have, when $K=0$:
\begin{enumerate}
    \item For $\mu_0$-a.e. $x \in A$ and every $t \in (0,1)$, $\Ric_{N}(\gamma_x'(t))=0$.
    \item All sectional curvatures along the geodesic $\gamma_x$ equals $0$ identically.
    \item Along the geodesic $\gamma_x$, the measure behaves as 
    $$e^{-\psi \circ \tF_t(x)} = (C_0r_xt + C_1)^{N-n}$$
    where $C_1$ and $C_0$ are the constants defined as in the proof of Theorem \ref{negativeRigidity}.
\end{enumerate}

When $K>0$, equality can be attained only if $A=B=Z_t(A,B)$ for all $t \in [0,1]$ up to sets of measure $0$; and when $K<0$ the inequality cannot attain equality.
\end{theorem}

\begin{proof}
    The conclusions when $K=0$ follows from the rigidity of the Borell-Brascamp-Lieb inequality with negative effective dimension, Theorem \ref{negativeRigidity}.

    On the other hand, when $K \neq 0$, it is possible to apply the porousity argument as in the proof of Theorem 4.2 of \cite{BaloghZoltanM.2018EiBi}, replacing the parameters $\frac{\cof{K,N}(tx)}{\cof{K,N}(x)}$ in which by $\bef{t}{K,N}(x)$, and derive the results respectively.
\end{proof}

\section{Rigidity on Finsler manifolds}
On Finsler manifolds, with the logarithmic density $\psi$ replaced by the Finsler distortion $\Psi$, and under the Finsler curvature-dimension condition, a Finsler Borell-Brascamp-Lieb inequality was shown in \cite{OhtaShin-ichi2009Fii}.

Therefore, it is expected that we have similar rigidity results of the Borell-Brascamp-Lieb inequality on Finsler manifolds. Indeed, in \cite{BaloghZoltanM.2018EiBi}, a rigidity result for unweighted Finsler manifolds was shown.

\begin{example}
If $m=m_{BH}$ is the Busemann-Hausdorff measure, the density is $\sigma_{BH}(p)=\frac{\omega_{n}}{\mathrm{vol}_{\mathbb{R}^{n}}B^+_{T_pM}(0,1)}$. Thus $\mathrm{vol}_{m_{BH}}B^+_{T_pM}(0,1)=\omega_{n}$, where $\omega_{n}$ is the standard unit Euclidean ball volume, and we have $$\V(v)|_{p}:= \log \Big(\frac{\mathrm{vol}_{g_v}B^+_{T_pM}(0,1)}{\omega_{n}} \Big)=\log \Big(\frac{\sqrt{\det g_{ij}(p,v)}\mathrm{vol}_{\mathbb{R}^{n}}B^+_{T_pM}(0,1)}{\omega_{n}} \Big).$$
\end{example}

We say that a Finsler manifold $(M,F,m)$ has $N$-Ricci curvature bounded below by $K$ if the value of $\Ric_N(v)$ defined in Subsection 2.2 is bounded below by $K$ for all vector $v$ of unit length.

Ohta in \cite{OhtaShin-ichi2009Fii} proved a general type Borell-Brascamp-Lieb inequality in terms of volume distortion along \cite{Cordero-ErausquinDario2001ARii}.
\begin{theorem}[Finsler Borell-Brascamp-Lieb inequality
{\cite[Theorem~1.1]{OhtaShin-ichi2009Fii}}]\label{OhtaBBL}
Let $(M,F)$ be a connected, forward complete,
$n$-dimensional $C^{\infty}$-Finsler manifold, let $m$ be an arbitrary positive $C^{\infty}$-measure on $M$.

Assume that nonnegative measurable functions $f_0,f_1,h:M\longrightarrow [0,\infty)$ are such that for measurable sets $A,B\subset M$,
\[
    \int_A f_0\,dm
    =
    \int_B f_1\,dm
    =
    1.
\]
If there exists $t\in(0,1)$ such that
\[
    \frac{1}{h(z)^{1/n}}
    \leq
    (1-t)
    \left(
        \frac{\mathfrak v_t^{>}(x,y)}{f_0(x)}
    \right)^{1/n}
    +
    t
    \left(
        \frac{\mathfrak v_t^{<}(x,y)}{f_1(y)}
    \right)^{1/n}
\]
for every $x\in A$, $y\in B$, and $z\in Z_t(x,y)$,
then
\[
    \int_M h\,dm\geq 1.
\]

Where in the above, $\mathfrak v_t^<(x,y)$ and $\mathfrak v_t^>(x,y)$ are the
\emph{volume distortion coefficients} defined by
\begin{equation}\label{eq:volume-distortion}
\begin{aligned}
\mathfrak v_t^<(x,y)
&:= \lim_{r\to 0}
\frac{\mathfrak{m}\bigl(Z_t(x,B^+(y,r))\bigr)}
     {\mathfrak{m}\bigl(B^+(y,tr)\bigr)}, \text { }
\mathfrak v_t^>(x,y)
&:= \lim_{r\to 0}
\frac{\mathfrak{m}\bigl(Z_t(B^-(x,r),y)\bigr)}
     {\mathfrak{m}\bigl(B^-(x,(1-t)r)\bigr)},
\end{aligned}
\end{equation}
(the symbols $<$ and $>$ represent the shapes of cones
we have in mind), where $B^+(x,r)$ and $B^-(x,r)$
are the forward and backward open balls with centre $x$
and radius $r$, respectively.
\end{theorem}

\subsection{Rigidity with finite and positive effective dimension}
Under the assumption of Ricci curvature being bounded from below, it is also possible to derive the following version of the Borell-Brascamp-Lieb inequality, via the interpolation inequality as in Lemma 1 of \cite{ZhangRongkai2026Rigidity}, corresponding to (8.5) in \cite{OhtaShin-ichi2009Fii}.

\begin{corollary}[{\cite[Corollary~8.3]{OhtaShin-ichi2009Fii}}]
\label{finslerBBL} Under the assumptions of Theorem \ref{OhtaBBL} and $z\in Z_{t}(A,B)$, let $N\in[n,\infty)$ and suppose that $\Ric_N(v)\geq K F^2(v) $ for every $v\in TM$. Let $f_0,f_1,h\geq0$ be measurable functions and let $A,B\subset M$ be Borel subsets satisfying $\int_A f_0\,dm
    =
    \int_B f_1\,dm
    =
    1$.
Suppose that for some $t\in(0,1)$,
\[
    h(z)^{-\frac1N}
    \leq
    (1-t)
    \beta^{1-t}_{K,N}\bigl(d_F(x,y)\bigr)^{\frac1N}
    f_0(x)^{-\frac1N}
    +
    t
    \beta^t_{K,N}\bigl(d_F(x,y)\bigr)^{\frac1N}
    f_1(y)^{-\frac1N}
\]
for every $(x,y)\in A\times B$, then
\[
    \int_M h\,dm\geq1.
\]
\end{corollary}

The above theorem can be expressed in terms of the $p$-mean via the same method in \cite{Cordero-ErausquinDario2001ARii}.

\begin{corollary}
\label{cor:finslerBBLpmean}
Under the assumptions of Corollary \ref{finslerBBL}, let
$p\in[-1/N,\infty]$. Suppose that
\[
    h(z)
    \geq
    M_t^p
    \left(
        \frac{f_0(x)}
        {\beta^{1-t}_{K,N}(d_F(x,y))},
        \frac{f_1(y)}
        {\beta^t_{K,N}(d_F(x,y))}
    \right)
\]
for all $(x,y)\in A\times B$ and $z\in Z_t(x,y)$. Then
\[
    \int_M h\,dm
    \geq
    M_t^{\frac{p}{1+Np}}
    \left(
        \int_M f_0\,dm,
        \int_M f_1\,dm
    \right),
\]
where we set
\[
    \frac{p}{1+Np}=-\infty
    \mbox{ when }p=-\frac1N,
    \qquad
    \frac{p}{1+Np}=\frac1N
    \mbox{ when }p=+\infty.
\]
\end{corollary}

Using Lemma 2 of \cite{ZhangRongkai2026Rigidity}, we can derive the following Finsler rigidity theorem. Below, $r_{x}:=F(\gamma_{x}'(t))$ ;  $\Psi_{\gamma_{x}}$ denotes the distortion of the measure along the geodesic $\gamma_x$; $\Psi_{\gamma_{x}}':=\partial_{v}\Psi_{\gamma_{x}}$ denotes the derivative of the volume distortion $\Psi_{\gamma_{x}}$ along the geodesic, and similarly $\Psi_{\gamma_{x}}''=\partial_{v}^{2}\Psi_{\gamma_{x}}$.

\begin{theorem}[Rigidity of Finsler Borell-Brascamp-Lieb inequality, finite dimension]
\label{finslerBBLrigidity}
Let $N\in[n,\infty)$ and assume that
$
    \Ric_N(v)\geq K F^2(v)
$
for every $v\in TM$. Suppose that equality of the
Borell-Brascamp-Lieb inequality is attained for some
$t=t_0\in(0,1)$.

Then, for $m$-a.e. $x\in\operatorname{supp}f_0$, along the transport geodesic
$\gamma_x(t):=\tF_t(x)$, we have that $\Ric_N\bigl(\gamma_x'(t)\bigr)
        =
        K F^2\bigl(\gamma_x'(t)\bigr)
        =
        Kr_x^2$, and every flag $P$ with flagpole $\gamma_x'(t)$ has flag curvature $\frac{K}{N-1}$. And the measure distortion satisfies the following conditions

\begin{enumerate}
    \item If $N>n$, $\Psi_{\gamma_{x}}$ satisfies $   \Psi_{\gamma_x}''
        -
        \frac{(\Psi_{\gamma_x}')^2}{N-n}
        =
        \frac{N-n}{N-1}Kr_x^2.$ Equivalently, $q_x(t)
        :=
        e^{-\frac{\Psi_{\gamma_x}(t)}{N-n}}$
    satisfies
    \[
        q_x''(t)
        =
        -\frac{Kr_x^2}{N-1}q_x(t).
    \]
    Consequently,
    \begin{eqnarray*}
        e^{-\Psi_{\gamma_x}(t)}
        =
        \left\{
        \begin{array}{cl}
        \displaystyle
        \left[
            C_0
            \sin\left(
                \sqrt{\frac{K}{N-1}}\,r_xt
            \right)
            +
            C_1
            \cos\left(
                \sqrt{\frac{K}{N-1}}\,r_xt
            \right)
        \right]^{N-n},
        & \mbox{when $K>0$,}
        \\[4mm]
        \displaystyle
        (C_0t+C_1)^{N-n},
        & \mbox{when $K=0$,}
        \\[4mm]
        \displaystyle
        \left[
            C_0
            \sinh\left(
                \sqrt{\frac{-K}{N-1}}\,r_xt
            \right)
            +
            C_1
            \cosh\left(
                \sqrt{\frac{-K}{N-1}}\,r_xt
            \right)
        \right]^{N-n},
        & \mbox{when $K<0$,}
        \end{array}
        \right.
    \end{eqnarray*}
    where $C_0$ and $C_1$ are determined by the initial values of
    $\Psi_{\gamma_x}$ and $\Psi_{\gamma_x}'$.

    \item If $N=n$, then
    \[
        \Psi_{\gamma_x}'(t)=0
    \]
    for all $t\in(0,1)$, and hence the distortion of $m$ is constant along $\gamma_x$.
\end{enumerate}
\end{theorem}

\begin{remark}
The conclusion on curvature in Theorem \ref{finslerBBLrigidity}
concerns all flags with flagpole $\gamma_x'(t)$. It does not in general imply that the Finsler metric has constant flag curvature on an open subset unless the transport directions generate all nonzero tangent directions there.
\end{remark}

\begin{corollary}
\label{zeroScurvatureRigidity}
Assume, in addition, that the $S$-curvature of $m$ vanishes along the transport geodesics, namely
\[
    \mathbf S_m\bigl(\gamma_x'(t)\bigr)
    =
    \Psi_{\gamma_x}'(t)
    =
    0.
\]
If $N>n$ and the transport geodesic is nonconstant, then equality in the Borell-Brascamp-Lieb inequality implies $K=0$
and $\mathbf K_F\bigl(v,P\bigr)=0$ for every flag $P$ containing $v=\gamma_x'(t)$.

In other words, when $K\neq0$, nontrivial equality in the Borell-Brascamp-Lieb inequality and vanishing
$S$-curvature along the geodesic will force the effective dimension to be $N=n$.
\end{corollary}

\begin{proof}
Fix $x$ and put $\gamma_x(t):=\tF_t(x)$ and $r_x:=F(\gamma_x'(1))$.
Since $\gamma_x$ is a constant-speed transport geodesic, we have $F(\gamma_x'(t))=r_x$ for every $t\in[0,1]$. Moreover, since $\gamma_x$ is assumed to be nonconstant, we have $r_x>0$.

Equality in the Borell-Brascamp-Lieb inequality implies that
\[
    \Ric_N(\gamma_x'(t))=Kr_x^2
\]
and that every flag with flagpole $\gamma_x'(t)$ has flag curvature $\mathbf K_F\bigl(v,P\bigr)
    =
    \frac{K}{N-1}.$ Taking the trace of the curvature endomorphism on
$\gamma_x'(t)^{\perp}$, we obtain
\[
    \Ric(\gamma_x'(t))
    =
    \frac{n-1}{N-1}Kr_x^2.
\]

On the other hand, by the definition of the weighted Finsler Ricci curvature,
\[
    \Ric_N(\gamma_x')
    =
    \Ric(\gamma_x')
    +
    \Psi_{\gamma_x}''
    -
    \frac{(\Psi_{\gamma_x}')^2}{N-n}.
\]
Substituting the preceding curvature equalities into this identity yields
\[
    Kr_x^2
    =
    \frac{n-1}{N-1}Kr_x^2
    +
    \Psi_{\gamma_x}''
    -
    \frac{(\Psi_{\gamma_x}')^2}{N-n}.
\]

Since the $S$-curvature of $m$ vanishes along $\gamma_x$, we have $
    \Psi_{\gamma_x}'(t)
    =
    \mathbf S_m(\gamma_x'(t))
    =
    0 $
for every $t\in[0,1]$. Therefore, $    \Psi_{\gamma_x}''(t)=0$, and the above differential equation reduces to
\[
    0
    =
    \frac{N-n}{N-1}Kr_x^2.
\]
Since $N>n$ and $r_x>0$, we have $\frac{N-n}{N-1}r_x^2>0.$ 
It follows that $K=0$.

\end{proof}

\begin{remark}
When $K=0$, the vanishing of the $S$-curvature along the geodesic does not force $N=n$. See Example 1 in \cite{ZhangRongkai2026Rigidity}. Indeed, let $(\mathbb R^n,F,m)$ be a Minkowski space equipped with its translation-invariant measure (for example, the Busemann-Hausdorff measure), let $A\subset \mathbb R^n$ be a bounded convex set of positive measure, and put $B=A+a$ for some $a\neq0$. Then
    \[
        Z_t(A,B)=A+ta \text{ and }
        m(Z_t(A,B))=m(A)=m(B).
    \]
Hence
    \[
        m(Z_t(A,B))^{1/N}
        =
        (1-t)m(A)^{1/N}+tm(B)^{1/N}
    \]
for every $N\geq n$, while the transport rays are nonconstant and the $S$-curvature vanishes identically.
\end{remark}

\subsection{Rigidity with infinite effective dimension}
The Borell-Brascamp-Lieb inequality when the effective dimension is infinite follows almost the same way as Theorem \ref{BBLonWRMinf}, thus we omit the proof.
\begin{theorem} \label{FinslerBBLinf}
    Under the assumptions of Theorem \ref{OhtaBBL}, suppose that $\Ric_\infty(v)\geq K F^2(v)$ for every $v\in TM$. Let $f_0,f_1,h\geq0$ be measurable functions satisfying that for Borel subsets $A,B \subset M$, $\int_A f_0 dm = \int_B f_1 dm = 1$ and for some $t \in (0,1)$,
    \begin{equation}\label{BBLcondinf}
        \log h(z)^{-1} \leq (1-t) \log \Big[ \bef{1-t}{K,\infty}(d(x,y))f_0(x)^{-1} \Big]  + t \log \Big[ \bef{t}{K,\infty}(d(x,y))f_1(y)^{-1} \Big]
    \end{equation}
    for all $(x,y) \in A \times B, z \in Z_t(x,y)$. Then $\int_M h dm \geq 1$.
\end{theorem}

The rigidity result is as follows. 
\begin{theorem}[Rigidity of Finsler Borell-Brascamp-Lieb inequality, infinite effective dimension]
\label{infiniteFinslerBBLRigidity}

Suppose that, for some $t=t_0\in(0,1)$, the Borell-Brascamp-Lieb inequality as in Theorem \ref{FinslerBBLinf} attains equality, that $ \int_Mh\,dm=1$. Letting $\tF_t$ be the optimal transport interpolation between $f_0m$ and $f_1m$,  for $m$-a.e.\ $x\in\supp f_0$, along the geodesic $\gamma_x$ we have that $        \Ric_\infty\bigl(\gamma_x'(t)\bigr)
        =
        Kr_x^2 $ and $
        \left.
        \R_{\gamma_x'(t)}
        \right|_{\gamma_x'(t)^\perp}
        =
        0
    $ for all $t\in[0,1]$. 
    In particular, the latter is equivalent to
        $\mathbf K_F\bigl(v,P\bigr)
        =
        0$
    for every flag $P$ whose flagpole is $\gamma_x'(t)$.

According to the sign of $K$, the measure distortion along an
equality transport ray has the following form:    
\begin{enumerate}
\item if $K>0$, it has Gaussian-type decay;
\item if $K=0$, it is exponential in $t$;
\item if $K<0$, it is the exponential of a positive quadratic
function, up to a linear factor in the exponent.
\end{enumerate}

\end{theorem}

\begin{proof}
We recall the weighted Jacobian of $\tF_t$ defined to be 
\[
J_t^m(x)
:=
e^{\Psi_{\gamma_x}(0)-\Psi_{\gamma_x}(t)}
\det D\tF_t(x),
\]
which satisfies the interpolation inequality, as on Riemannian manifolds
\[
\log J_t^m(x)
\geq
(1-t)\log J_0^m(x)
+t\log J_1^m(x)+\frac{K}{2}t(1-t)r_x^2.
\]
Equality in the Borell-Brascamp-Lieb inequality forces equality in this interpolation inequality along almost every transport ray.

Let $\U_x(t)$ be the logarithmic derivative of the Jacobi tensor along $\gamma_x$. The Finsler Riccati equation and the definition of the distortion give
\[
    \frac{d^2}{dt^2}\log J_t^m(x)
    =
    -\Ric_\infty(\gamma_x'(t))
    -
    \tr\bigl(\U_x(t)^2\bigr).
\]
Therefore,
\[
    \frac{d^2}{dt^2}\log J_t^m(x)
    \leq
    -Kr_x^2.
\]
Equality in the interpolation inequality implies $\Ric_\infty(\gamma_x'(t))=Kr_x^2$
and $\tr\bigl(\U_x(t)^2\bigr)=0$.

Since $\U_x(t)$ is self-adjoint with respect to
$g_{\gamma_x'(t)}$, it follows that
$
    \U_x(t)=0.
$
The Riccati equation
$
    \U_x'
    +
    \U_x^2
    +
    \R_{\gamma_x'}
    =
    0
$
then yields $\R_{\gamma_x'}=0.$ Consequently,
\[
    \Ric(\gamma_x')=0.
\]

Since $
    \Ric_\infty(\gamma_x')
    =
    \Ric(\gamma_x')
    +
    \Psi_{\gamma_x}'',
$
we conclude that
$
    \Psi_{\gamma_x}''
    =
    Kr_x^2.
$
Integrating twice and noticing the initial conditions
\[
\Psi_{\gamma_x}(0)
=
\mathcal V_m\bigl(\gamma_x'(0)\bigr)
\text { and }
\Psi_{\gamma_x}'(0)
=
\mathbf S_m\bigl(\gamma_x'(0)\bigr),
\]
we obtain the explicit formula of the solution
\[
\Psi_{\gamma_x}(t)
=
\Psi_{\gamma_x}(0)
+
\mathbf S_m\bigl(\gamma_x'(0)\bigr)t
+
\frac{Kr_x^2}{2}t^2.
\]
Consequently,
\[
e^{-\Psi_{\gamma_x}(t)}
=
e^{-\Psi_{\gamma_x}(0)}
\exp\left[
-\mathbf S_m\bigl(\gamma_x'(0)\bigr)t
-
\frac{Kr_x^2}{2}t^2
\right].
\]

\end{proof}

\subsection{Rigidity with negative effective dimension}
On Finsler manifolds with $\Ric_N(v) \geq K F^2(v)$, for $N<0$ by the same method it is also possible to establish the Borell-Brascamp-Lieb inequality, and derive its rigidity result.

On such spaces, the Borell-Brascamp-Lieb inequality takes the form below.
\begin{theorem}
\label{negativefinslerBBL}
Let $N<0$ and suppose that $\Ric_N(v)\geq K F^2(v)$ for every $v\in TM$. Let $f_0,f_1,h\geq0$ be measurable functions and let
$A,B\subset M$ be Borel subsets satisfying
\[
    \int_A f_0\,dm
    =
    \int_B f_1\,dm
    =
    1.
\]
Suppose that, for some $t\in(0,1)$,
\[
    h(z)^{-\frac1N}
    \geq
    (1-t)
    \beta^{1-t}_{K,N}\bigl(d_F(x,y)\bigr)^{\frac1N}
    f_0(x)^{-\frac1N}
    +
    t
    \beta^t_{K,N}\bigl(d_F(x,y)\bigr)^{\frac1N}
    f_1(y)^{-\frac1N}
\]
for every $(x,y)\in A\times B$ and every $z\in Z_t(x,y)$. Then
$ \int_M h\,dm\geq1.$
\end{theorem}

And by the same proof as that of Theorem \ref{negativeRigidity}, we derive the following rigidity theorem.

\begin{theorem}[Rigidity of Finsler Borell-Brascamp-Lieb inequality, negative effective dimension]
\label{finslerBBLnegative}
Let $N<0$ and suppose that $\Ric_N(v)\geq K F^2(v)$ for every $v\in TM$. Suppose that equality in the corresponding negative-dimensional Borell-Brascamp-Lieb inequality is attained for some $t=t_0\in(0,1)$.

Then, for $m$-a.e. $x\in\operatorname{supp}f_0$, along $\gamma_x(t):=\tF_t(x)$, we have $\Ric_N\bigl(\gamma_x'(t)\bigr)
    =
    Kr_x^2,$
and $\mathbf K_F\bigl(v,P\bigr)
    =
    \frac{K}{N-1}$
for every flag $P$ with flagpole $v=\gamma_x'(t)$.

Moreover, we have the following rigidity on the measure distortion along $\gamma_x$:
\begin{eqnarray*}
    e^{-\Psi_{\gamma_x}(t)}
    =
    \left\{
    \begin{array}{cl}
    \displaystyle
    \left[
        C_0
        \sinh\left(
            \sqrt{\frac{K}{1-N}}\,r_xt
        \right)
        +
        C_1
        \cosh\left(
            \sqrt{\frac{K}{1-N}}\,r_xt
        \right)
    \right]^{N-n},
    & \mbox{when $K>0$,}
    \\[4mm]
    \displaystyle
    (C_0t+C_1)^{N-n},
    & \mbox{when $K=0$,}
    \\
    \displaystyle
    \left[
        C_0
        \sin\left(
            \sqrt{\frac{-K}{1-N}}\,r_xt
        \right)
        +
        C_1
        \cos\left(
            \sqrt{\frac{-K}{1-N}}\,r_xt
        \right)
    \right]^{N-n},
    & \mbox{when $K<0$,}
    \end{array}
    \right.
\end{eqnarray*}
where $C_0$ and $C_1$ are determined by the initial values.
\end{theorem}

\begin{remark}
The preceding rigidity results (Theorem \ref{finslerBBLrigidity}, Corollary \ref{zeroScurvatureRigidity}, Theorem \ref{infiniteFinslerBBLRigidity} and Theorem \ref{finslerBBLnegative}) should be compared with the
Finsler curvature rigidity theorem of Balogh and Kristály \cite{BaloghZoltanM.2018EiBi}. Their result is formulated on a forward geodesically complete $n$-dimensional Finsler manifold equipped with
the Finsler measure $m_F$, under the assumptions $\Ric_F(v)\geq (n-1)kF^{2}(v)$ for every unit vector $v\in TM$ and that the mean covariation vanishes. Note that the latter condition corresponds to the vanishing of the $S$-curvature of the reference measure.

Equality in the Borell-Brascamp-Lieb inequality then implies that along almost every transport geodesic, every flag whose flagpole is tangent to the transport geodesic has flag curvature equal to $k$. They also obtain the corresponding pointwise equality relations among the functions appearing in the Borell-Brascamp-Lieb inequality for the full range $p\geq-1/n$.

The results here differ in that they are formulated for a general positive smooth measure $m$ and an effective dimension $N$, under the weighted curvature condition
\[
    \Ric_N(v)\geq K F^2(v).
\]
No vanishing assumption on the $S$-curvature is imposed. In addition to the flag-curvature conclusion
\[
    \mathbf K_F\bigl(v,P\bigr)
    =
    \frac{K}{N-1},
\]
equality also determines the behaviour of the reference measure along the transport geodesics. More precisely, if
\[
    \Psi_{\gamma_x}(t)
    :=
    \mathcal V_m\bigl(\gamma_x'(t)\bigr),
\]
then
\[
    \Psi_{\gamma_x}''
    -
    \frac{(\Psi_{\gamma_x}')^2}{N-n}
    =
    \frac{N-n}{N-1}Kr_x^2,
\]
or equivalently, $
    q_x(t)
    :=
    e^{-\frac{\Psi_{\gamma_x}(t)}{N-n}}$
satisfies
\[
    q_x''(t)
    +
    \frac{Kr_x^2}{N-1}q_x(t)
    =
    0.
\]
This measure-rigidity conclusion is absent from
\cite{BaloghZoltanM.2018EiBi}, since their vanishing mean-covariation assumption already forces the distortion to be constant along geodesics.

When $N=n$, the condition $\Ric_n\geq K$ requires the
$S$-curvature to vanish. Taking
\[
    K=(n-1)k,
\]
the flag-curvature conclusion reduces to
\[
    \mathbf K_F\bigl(v,P\bigr)=k.
\]
Hence the curvature part of the result of Balogh and Kristály is precisely the $N=n$ specialization of the present weighted formulation. 

We also point out that Balogh and Kristály's theorem contains a complete $p$-dependent functional equality characterization, whereas the curvature and measure conclusions above do not by themselves provide all such pointwise relations. A full weighted analogue of their functional equality theorem must therefore be    established separately when it is needed, for instance, in passing from equality in the Brunn-Minkowski inequality to simultaneous pointwise equalities of the distortion coefficients.

\end{remark}

\section{Finsler Brunn-Minkowski inequality}
By the same procedure as in the Riemannian case, it is also possible to derive the Brunn-Minkowski inequality on Finsler manifolds. As in the preceding sections, here we discuss the rigidity results case by case, in terms of the effective dimension $N$.

\subsection{Rigidity with finite and positive effective dimension}
As in the Riemannian case, when $N\ge n$, we pick
$
f_0
:=
\beta_{K,N}^{1-t}(\Theta_{A,B})\mathbf{1}_A,
f_1
:=
\beta_{K,N}^{t}(\Theta_{A,B})\mathbf{1}_B,
$
and $h:=\mathbf{1}_{Z_t(A,B)}$, where $\Theta_{A,B}$ is defined as \[
\Theta_{A,B}
:=
\left\{
\begin{array}{cl}
\displaystyle
\inf_{(x,y)\in A\times B}d(x,y),
& \mbox{when $K\geq0$,}
\\
\sup\limits_{(x,y)\in A\times B}d(x,y),
& \mbox{when $K<0$.}
\end{array}
\right.
\]

It is easy to see that the condition
\[
h(z)
\geq
M_t^p
\left(
\frac{f_0(x)}
{\beta_{K,N}^{1-t}(d(x,y))},
\frac{f_1(y)}
{\beta_{K,N}^{t}(d(x,y))}
\right)
\]
is satisfied for every $z\in Z_t(x,y)$. Letting $p=+\infty$, the
Borell-Brascamp-Lieb inequality implies the Brunn-Minkowski inequality.

\begin{corollary}[\cite{OhtaShin-ichi2009Fii}, ~Corollary~9.4]
\label{NpositivefinslerBM}
Let $N\in[n,\infty)$ and suppose that $\Ric_N(v)\geq K F^2(v)$.
For Borel subsets $A,B\subset M$ of positive and finite measure,
\[
    m\bigl(Z_t(A,B)\bigr)^{\frac1N}
    \geq
    (1-t)
    \inf_{x\in A, y\in B}\beta^{1-t}_{K,N}(d(x,y))^{\frac1N}
    m(A)^{\frac1N}
    +
    t
    \inf_{x\in A, y\in B}\beta^t_{K,N}(d(x,y))^{\frac1N}
    m(B)^{\frac1N}.
\]
\end{corollary}

\begin{remark}\label{BMmononicity}
Note that when $N\ge n$ and $K>0$, the map $r_x\mapsto \beta^{t}_{K,N}(r_x)^{\frac1N}$ is non-decreasing, whilst when $N\ge n$ and $K\le0$, the map $r_x\mapsto \beta^{t}_{K,N}(r_x)^{\frac1N}$ is decreasing thus $$\inf\limits_{x\in A, y\in B}\beta^{t}_{K,N}(d(x,y))^{\frac1N}=\beta^{t}_{K,N}(\Theta_{A,B})^\frac{1}{N}.$$

\end{remark}

We also have the following Finsler version of rigidity results of Brunn-Minkowski inequality.

\begin{theorem}[Rigidity of the Finsler 
Brunn-Minkowski inequality, finite effective dimension and null curvature bound]
\label{finslerBMzero}
Let $N\in[n,\infty)$ and suppose that $\Ric_N(v)\geq0$ for all $v\in TM$. Let $A,B\subset M$ be Borel subsets of positive and finite measure which differ from forward geodesically convex sets only by sets of measure zero.

Suppose that, for some $t_0\in(0,1)$,
$
    m\bigl(Z_{t_0}(A,B)\bigr)^{\frac1N}
    =
    (1-t_0)m(A)^{\frac1N}
    +
    t_0m(B)^{\frac1N}.
$
Then, for $m$-a.e. $x\in A$, along the optimal transport geodesic $\gamma_x(t):=\tF_t(x)$ from $A$ to $B$,
$
    \Ric_N\bigl(\gamma_x'(t)\bigr)=0,
\text{ and }
    \left.
    \R_{\gamma_x'(t)}
    \right|_{\gamma_x'(t)^\perp}
    =0,
$
and hence $\mathbf K_F\bigl(v,P\bigr)=0$ for every flag $P$ containing $v=\gamma_x'(t)$.

If $N>n$, the distortion of the measure satisfies
$
    e^{-\Psi_{\gamma_x}(t)}
    =
    (C_0t+C_1)^{N-n}.
$
\end{theorem}

\begin{theorem}[Rigidity of the Finsler Brunn-Minkowski inequality, finite dimension and nonzero curvature]
\label{finslerBMnonzero}
Let $N\in[n,\infty)$, and let $A,B\subset M$ be compact, forward geodesically convex subsets of finite and positive measure.

If $\Ric_N(v)\geq K F^2(v)$ with $K>0$, and equality in the Finsler Brunn-Minkowski inequality is attained for some $t_0\in(0,1)$, then
\[
    A=B=Z_t(A,B)
\]
for every $t\in[0,1]$, up to sets of $m$-measure zero.

If $\Ric_N(v)\geq K F^2(v)$ with $K<0$, then equality in the Finsler Brunn-Minkowski inequality cannot be attained by compact, forward geodesically convex subsets of finite and positive measure.
\end{theorem}

\subsection{Rigidity with infinite effective dimension} \label{FinslerlogBM}

Let $(M,F,m)$ be a connected, forward complete,
$n$-dimensional smooth Finsler manifold equipped with a positive smooth measure $m$. We can define a subspace $\mathcal P^{2}$ of Borel probability measures as the subset consisting of measures which have finite 2nd-moment, i.e., $\int_{M} \bigl(d^{2}(x,y)+d^{2}(y,x)\bigr)\mu(dy)<\infty$ for some $x\in M$.

For two probability measures $\mu_0,\mu_1\in\mathcal P^2(M)$, define
the directed quadratic Wasserstein distance by
\[
    W_{2,F}(\mu_0,\mu_1)^2
    :=
    \inf_{\pi\in\Pi(\mu_0,\mu_1)}
    \int_{M\times M}d_F(x,y)^2\,d\pi(x,y).
\]

\begin{theorem}[Logarithmic Finsler Brunn-Minkowski inequality]
\label{thm:infiniteFinslerBM}
    Suppose that $ \Ric_\infty(v)\geq K F^2(v)$ for every $v\in TM$. Let $A,B\subset M$ be bounded Borel subsets
    satisfying $0<m(A),m(B)$.
    Setting $
        \mu_0
        :=
        \frac{\mathbf 1_A}{m(A)}m,
        \text{ }
        \mu_1
        :=
        \frac{\mathbf 1_B}{m(B)}m$, then for every $t\in(0,1)$,
    \[
        \log m\bigl(Z_t(A,B)\bigr)
        \geq
        (1-t)\log m(A)
        +
        t\log m(B)
        +
        \frac{K}{2}t(1-t)
        W_{2,F}(\mu_0,\mu_1)^2.
    \]
\end{theorem}
For reference in the discussions on rigidity, here we record a proof of the inequality as in \cite{ComparisonFinslerGeom}.
\begin{proof}
By Jensen's inequality and the displacement convexity of the relative entropy along the optimal transportation $\mu_t$ from $\mu_0$ to $\mu_1$, we have
\begin{equation} \label{Jensen_entropy_ineq}
    -\log m(Z_{t}(A,B))\leq\Ent_m(\mu_{t})\le (1-t)\Ent_m(\mu_0)+t\Ent_m(\mu_1)-\frac{K}{2}t(1-t)W_{2,F}(\mu_0,\mu_1)^2.
\end{equation}

Since we also have that $\Ent_m(\mu_0) = -\log m(A)$ and $\Ent_m(\mu_1) = -\log m(B)$ due to the definitions of $\mu_0$ and $\mu_1$, the above inequality yields the desired result.
\end{proof}

\begin{theorem}[Rigidity of the logarithmic Finsler
Brunn-Minkowski inequality]
\label{thm:infiniteFinslerBMRigidity}
    Let the assumptions of Theorem
    \ref{thm:infiniteFinslerBM} hold. Suppose that equality is attained
    for some $t=t_0\in(0,1)$, namely
    \[
        \log m\bigl(Z_{t_0}(A,B)\bigr)
        =
        (1-t_0)\log m(A)
        +
        t_0\log m(B)
        +
        \frac{K}{2}t_0(1-t_0)
        W_{2,F}(\mu_0,\mu_1)^2.
    \]

    Let $\mu_t
        =
        (\tF_t)_\#\mu_0
        =
        \rho_t m$ be the optimal transportation interpolation, with $\gamma_x(t)
        :=
        \tF_t(x),
        \text{ }
        r_x
        :=
        d_F\bigl(x,\tF_1(x)\bigr),$ the following conclusions hold.

    \begin{enumerate}
        \item The intermediate measure at $t=t_0$ is the normalised
        restriction of $m$ to $Z_{t_0}(A,B)$:
        \[
            \mu_{t_0}
            =
            \frac{\mathbf 1_{Z_{t_0}(A,B)}}
            {m(Z_{t_0}(A,B))}m
        \]
        up to a set of $m$-measure zero.

        \item For $\mu_0$-a.e.\ $x\in A$ and every $t\in(0,1)$, $\Ric_\infty\bigl(\gamma_x'(t)\bigr)
            =
            Kr_x^2.$     

        \item The transverse curvature endomorphism vanishes: $\mathcal R_{\gamma_x'(t)}|_{\gamma_x'(t)^\perp}
            =
            0$.

        Equivalently, every flag $P$ with flagpole
        $v = \gamma_x'(t)$ satisfies $\mathbf K_F\bigl(v,P\bigr)
            =
            0.$

        \item The measure distortion satisfies $\Psi_{\gamma_x}''(t)
            =
            Kr_x^2$.
        Consequently,
        \[
            \Psi_{\gamma_x}(t)
            =
            \Psi_{\gamma_x}(0)
            +
            \Psi_{\gamma_x}'(0)t
            +
            \frac{Kr_x^2}{2}t^2,
        \]
        where $\Psi_{\gamma_x}(0)
            =
            \mathcal V_m\bigl(\gamma_x'(0)\bigr)
        \text { and }
            \Psi_{\gamma_x}'(0)
            =
            \mathbf S_m\bigl(\gamma_x'(0)\bigr)$.
        Hence
        \[
        \begin{split}
            e^{-\Psi_{\gamma_x}(t)}
            ={}&
            e^{-\Psi_{\gamma_x}(0)}
            \exp\left[
                -\mathbf S_m\bigl(\gamma_x'(0)\bigr)t
                -
                \frac{Kr_x^2}{2}t^2
            \right].
        \end{split}
        \]
    \end{enumerate}
\end{theorem}

\begin{proof}
Equality in the logarithmic Brunn-Minkowski inequality at $t=t_0$ forces equality in both inequalities in \eqref{Jensen_entropy_ineq}, that both the entropy lower bound $-\log m(Z_{t_0}(A,B))\leq\Ent_m(\mu_{t_0})$ and the entropy convexity inequality attain equality. Since  $\int_{Z_{t_0}(A,B)} \mu_{t_{0}}=1$, the equality case in Jensen's inequality gives $\rho_{t_0}=m(Z_{t_0}(A,B))^{-1}$ for $m$-a.e. in $Z_{t_0}(A,B)$. Thus $\mu_{t_0}=m(Z_{t_0}(A,B))^{-1}\mathbf 1_{Z_{t_0}(A,B)}m$, and
\[
\begin{aligned}
\Ent_m(\mu_{t_0})
=(1-t_0)\Ent_m(\mu_0)+t_0\Ent_m(\mu_1)-\frac{K}{2}t_0(1-t_0)W_{2,F}(\mu_0,\mu_1)^2.
\end{aligned}
\]

For $\mu_0$-almost every $x\in A$, let $    \gamma_x(t)=\tF_t(x)$ as usual, with speed being $r_x$. 

We distinguish between stationary and nonstationary
transport rays. If $r_x=0$, then
$\tF_1(x)=x$, and the minimizing geodesic is constant.
Consequently,
\[
    \gamma_x(t)=x,\quad \tF_t(x)=x
    \quad\text{for all }t\in[0,1].
\]
Such points constitute the stationary part of the
transport, where no mass is displaced. This case requires
separate consideration because the fundamental tensor
$g_v$ of a general Finsler metric is defined only for
$v\neq0$, so the usual Jacobi-field calculations along
nonconstant geodesics cannot be applied directly when
$\gamma'_x=0$.

Nevertheless, the stationary part causes no difficulty
for the Jacobian equation. Indeed, the interpolation map
$\tF_t$ agrees with the identity on the stationary set.
At almost every density point of this set, its
measure-theoretic differential is therefore the identity.
Hence its weighted Jacobian satisfies
\[
    J_t^m(x)=1
    \qquad\text{for $\mu_0$-almost every $x$ with $r_x=0$}.
\]
Equivalently, the restriction of the initial measure
to the stationary set is unchanged by the interpolation.
The almost-everywhere injectivity of the transport maps
ensures that this stationary part can be separated from
the transported mass along nonconstant geodesics.

We now consider the points where $r_x>0$. In this case,
$\gamma'_x(t)\neq0$ for all $t\in[0,1]$, and the
Jacobi-field construction is applicable along $\gamma_x$.
The weighted Jacobian $J_t^m(x)$ measures the infinitesimal
volume distortion of $\tF_t$ with respect to the reference
measure $m$. By the almost-everywhere differentiability
and Jacobian results for optimal transport, together with
the Jacobi-field description of the transport differential,
we may restrict attention to a $\mu_0$-full measure set
on which the relevant Jacobians are well defined and
positive. In particular,
\[
    J_0^m(x)=1,\qquad J_t^m(x)>0
    \quad\text{for }0< t\leq1.
\]
We refer to
\cite[Theorem~5.2, Proposition~5.3, Lemmas~6.1-6.2,
and Section~8.2]{OhtaShin-ichi2009Fii}
for these almost-everywhere results and the corresponding
Jacobi-field construction.

Since $\mu_t=(\tF_t)_\#\mu_0$ and
$\mu_t=\rho_t m$, the Monge-Ampère equation gives
\[
    \rho_0(x)
    =\rho_t(\tF_t(x))J_t^m(x)
\]
for $\mu_0$-almost every $x\in A$. On the stationary
part, this reduces to
$\rho_t(x)=\rho_0(x)$ because $J_t^m(x)=1$.
On the nonstationary part, it expresses the conservation
of mass under the local volume distortion of $\tF_t$.

Consequently, using the definition of relative entropy
and the pushforward relation, we obtain
\[
\begin{aligned}
    \Ent_m(\mu_t)
    &=\int_M\log\rho_t(y)\,d\mu_t(y)\\
    &=\int_A\log\rho_t(\tF_t(x))\,d\mu_0(x)\\
    &=\int_A
      \log\left(\frac{\rho_0(x)}{J_t^m(x)}\right)
      \,d\mu_0(x)\\
    &=\Ent_m(\mu_0)
      -\int_A\log J_t^m(x)\,d\mu_0(x).
\end{aligned}
\]
Here the integral is understood whenever the relevant
entropy and logarithmic Jacobian terms are well defined.
This identity relates the evolution of entropy to the
volume distortion of the optimal transport maps and
will be used below to analyze the equality case.

Along a nonconstant transport ray, choose a Chern-parallel $g_{\gamma_x'}$-orthonormal frame and let $\mathcal A_x(t)$ be the associated Jacobi tensor, normalised by $\mathcal A_x(0)=I$. Its logarithmic derivative $\mathcal U_x(t)=D_t\mathcal A_x(t)\mathcal A_x(t)^{-1}$ is self-adjoint, and the weighted Jacobian can also be expressed as $$J_t^m(x)=e^{\Psi_{\gamma_x}(0)-\Psi_{\gamma_x}(t)}\det\mathcal A_x(t).$$ 

The Riccati equation $\mathcal U_x'+\mathcal U_x^2+\mathcal R_{\gamma_x'}=0$ therefore yields
\[
\frac{d^2}{dt^2}\log J_t^m(x)
=-\Ric_\infty(\gamma_x'(t))-\tr\bigl(\mathcal U_x(t)^2\bigr)
\leq-Kr_x^2.
\]
Consequently, the function $t\mapsto\log J_t^m(x)-t\log J_1^m(x)-\frac{K}{2}t(1-t)r_x^2$ is concave and vanishes at both endpoints, so it is nonnegative on $[0,1]$. On the stationary part, this function is identically zero.

Since $W_{2,F}(\mu_0,\mu_1)^2=\int_A r_x^2\,d\mu_0(x)$, the entropy identity and equality at $t=t_0$ give
\[
\int_A\left[
\log J_{t_0}^m(x)-t_0\log J_1^m(x)
-\frac{K}{2}t_0(1-t_0)r_x^2
\right]\,d\mu_0(x)=0.
\]
The integrand is nonnegative, so it vanishes for $\mu_0$-a.e.\ $x$. For each such $x$, the preceding concave function vanishes at $0$, $t_0$ and $1$, and hence vanishes identically. Differentiating this pointwise identity along each nonconstant ray gives
\[
\bigl(\Ric_\infty(\gamma_x'(t))-Kr_x^2\bigr)+\tr\bigl(\mathcal U_x(t)^2\bigr)=0
\qquad\text{for every }t\in(0,1).
\]
Both summands are nonnegative, so $\Ric_\infty(\gamma_x'(t))=Kr_x^2$ and $\tr(\mathcal U_x(t)^2)=0$. Because $\mathcal U_x(t)$ is self-adjoint, the latter identity implies $\mathcal U_x(t)=0$. This holds throughout $(0,1)$ and the Riccati equation then gives $\mathcal R_{\gamma_x'(t)}=0$. Thus $\mathbf K_F(P)=0$ for every two-plane $P$ containing $\gamma_x'(t)$, and $\Ric(\gamma_x'(t))=0$.

It follows from $\Ric_\infty(\gamma_x'(t))=\Ric(\gamma_x'(t))+\Psi_{\gamma_x}''(t)$ that $\Psi_{\gamma_x}''(t)=Kr_x^2$. Using $\Psi_{\gamma_x}(0)=\mathcal V_m(\gamma_x'(0))$ and $\Psi_{\gamma_x}'(0)=\mathbf S_m(\gamma_x'(0))$, integration gives
\[
\Psi_{\gamma_x}(t)
=\Psi_{\gamma_x}(0)
+\mathbf S_m(\gamma_x'(0))t
+\frac{Kr_x^2}{2}t^2.
\]
Therefore, along $\mu_0$-almost every nonconstant transport ray,
\[
e^{-\Psi_{\gamma_x}(t)}
=e^{-\Psi_{\gamma_x}(0)}
\exp\left[-\mathbf S_m(\gamma_x'(0))t-\frac{Kr_x^2}{2}t^2\right].
\]
\end{proof}

\subsection{Rigidity with negative effective dimension}
\begin{theorem}[\cite{OhtaShin-ichi2016(Nat},~Theorem~4.8]
\label{negativefinslerBM}
Let $N<0$ and suppose that $M$ satisfies $\Ric_N(v)\geq K F^2(v)$. For Borel subsets $A,B\subset M$ of positive and finite measure,
\[
    m\bigl(Z_t(A,B)\bigr)^{\frac1N}
    \leq
    (1-t)
    \sup_{x\in A, y\in B}\beta^{1-t}_{K,N}(d(x,y))^{\frac1N}
    m(A)^{\frac1N}
    +
    t
    \sup_{x\in A, y\in B}\beta^t_{K,N}(d(x,y))^{\frac1N}
    m(B)^{\frac1N}.
\]
\end{theorem}

\begin{theorem}[Rigidity of the Finsler
Brunn-Minkowski inequality, negative effective dimension]
\label{thm:negativeFinslerBMRigidity}
Let the assumptions of Theorem
\ref{negativefinslerBM} hold. Suppose that equality is attained
for some $t=t_0\in(0,1)$.

Let
$
    \mu_0
    :=
    \frac{\mathbf 1_A}{m(A)}m,
    \text{ }
    \mu_1
    :=
    \frac{\mathbf 1_B}{m(B)}m,
$
and let $\mu_t
    =
    (\tF_t)_\#\mu_0$ 
be the optimal transport interpolation from $\mu_0$ to $\mu_1$.
When $K=0$, for $m$-a.e.\ $x\in A$, the following hold.

\begin{enumerate}
    \item At $t=t_0$, the interpolated measure is uniform on the
    intermediate set:
    \[
        \mu_{t_0}
        =
        \frac{\mathbf 1_{Z_{t_0}(A,B)}}
        {m(Z_{t_0}(A,B))}m
    \]
    up to a set of measure zero.

    \item The weighted Ricci curvature attains its lower bound:
    $\Ric_N\bigl(\gamma_x'(t)\bigr)
        =
        Kr_x^2$

    \item The transverse curvature endomorphism satisfies $
        \R_{\gamma_x'(t)}|_{\gamma_x'(t)^\perp} = 0. $
    Equivalently, every flag $P$ with flagpole
    $v = \gamma_x'(t)$ satisfies $\mathbf K_F\bigl(v,P\bigr)
        =
        0.$

    \item The distortion of the measure along the geodesic $\gamma_x$ satisfies
    \begin{eqnarray*}
        e^{-\Psi_{\gamma_x}(t)}
        =
        \bigl(C_0(x)t+C_1(x)\bigr)^{N-n}.
    \end{eqnarray*}

\end{enumerate}

When $K>0$, equality is attained only when
\[
    A=B=Z_t(A,B)
\]
for every $t\in[0,1]$, up to sets of measure zero; and when $K<0$, assume that the required geodesics can be extended in the needed for the porosity argument, equality cannot be attained by convex compact sets.
\end{theorem}

\begin{proof}
The conclusions concerning the measure and curvature follows from the rigidity theorem of the Borell-Brascamp-Lieb inequality. 

For $K\neq0$, the function
\[
r_x
\longmapsto
\beta_{K,N}^{t}(r_x)^{\frac1N}
\]
is strictly monotone. More precisely, it is decreasing when $K>0$ and increasing when $K<0$ (see Remark \ref{BMmononicity}). Hence the coefficient equalities in Theorem \ref{thm:negativeFinslerBMRigidity} imply
\[
r_x
=
\Theta_{A,B}
\]
for almost every $x\in A$, where
\[
\Theta_{A,B}
:=
\left\{
\begin{array}{cl}
\displaystyle
\inf_{(x,y)\in A\times B}d(x,y),
& \mbox{when $K\geq0$,}
\\
\sup\limits_{(x,y)\in A\times B}d(x,y),
& \mbox{when $K<0$.}
\end{array}
\right.
\]
The conclusion follows from the same minimum-distance and
maximum-distance porosity arguments as in the finite
positive-dimensional case.
\end{proof}

\bibliographystyle{plainurl}
\bibliography{Primo_BibTeX.bib}

\begin{thebibliography}{10}

\bibitem{BacherKathrin2010OBIo}
K.~Bacher.
\newblock {On Borell-Brascamp-Lieb Inequalities on Metric Measure Spaces}.
\newblock {\em {Potential Analysis}}, 33(1):1--15, 2010.

\bibitem{BaloghZoltanM.2018EiBi}
Z.~M. Balogh and A.~Krist\'aly.
\newblock {Equality in Borell–Brascamp–Lieb Inequalities on Curved Spaces}.
\newblock {\em Advances in Mathematics}, 339:453--494, 2018.

\bibitem{Bao_Chern_Shen_Finsler}
D~Bao, S.-S. Chern, and Z~Shen.
\newblock {\em {An Introduction to Riemann—Finsler Geometry}}, volume 200.
\newblock Springer New York, United States, 2000.

\bibitem{Cordero-ErausquinDario2001ARii}
D.~Cordero-Erausquin, R.~J. McCann, and M.~Schmuckenschläger.
\newblock {A Riemannian Interpolation Inequality à la Borell, Brascamp and Lieb}.
\newblock {\em Inventiones Mathematicae}, 146(2):219--257, 2001.

\bibitem{LottJohn2009Rcfm}
J.~Lott and C.~Villani.
\newblock {Ricci Curvature for Metric-Measure Spaces via Optimal Transport}.
\newblock {\em Annals of Mathematics}, 169(3):903--991, 2009.

\bibitem{MagnaboscoMattia2023Omal}
M.~Magnabosco and C.~Rigoni.
\newblock {Optimal Maps and Local-to-global Property in Negative Dimensional Spaces with Ricci Curvature Bounded from Below}.
\newblock {\em Tôhoku Mathematical Journal}, 75(4), 2023.

\bibitem{Magnabosco_Rigoni_Sosa_2023Comm}
M.~Magnabosco, C.~Rigoni, and G.~Sosa.
\newblock {Convergence of Metric Measure Spaces satisfying the CD Condition for Negative Values of the Dimension Parameter}.
\newblock {\em Nonlinear Analysis}, 237:113366--, 2023.

\bibitem{MaiCongHung2019Rfti}
C.~H. Mai.
\newblock {Rigidity for the Isoperimetric Inequality of Negative Effective Dimension on Weighted Riemannian Manifolds}.
\newblock {\em Geometriae Dedicata}, 202(1):213--232, 2019.

\bibitem{McCannR.J.2001Pfom}
R.~J. McCann.
\newblock {Polar Factorization of Maps on Riemannian Manifolds}.
\newblock {\em Geometric and Functional Analysis}, 11(3):589--608, 2001.

\bibitem{OhtaShin-ichi2009Fii}
S.~Ohta.
\newblock {Finsler Interpolation Inequalities}.
\newblock {\em Calculus of Variations and Partial Differential Equations}, 36(2):211--249, 2009.

\bibitem{Ohta_2014}
S.~Ohta.
\newblock {\em {Ricci Curvature, Entropy, and Optimal Transport}}, page 145–200.
\newblock London Mathematical Society Lecture Note Series. Cambridge University Press, 2014.

\bibitem{OhtaShin-ichi2016(Nat}
S.~Ohta.
\newblock {(K, N)-Convexity and the Curvature-Dimension Condition for Negative N}.
\newblock {\em The Journal of Geometric Analysis}, 26(3):2067--2096, 2016.

\bibitem{OHTAShin-ichi2018Ndai}
S.~Ohta.
\newblock {Needle Decompositions and Isoperimetric Inequalities in Finsler Geometry}.
\newblock {\em Journal of the Mathematical Society of Japan}, 70(2):651--693, 2018.

\bibitem{ComparisonFinslerGeom}
S.~Ohta.
\newblock {\em {Comparison Finsler Geometry}}.
\newblock Springer Monographs in Mathematics. Springer International Publishing, Cham, 1st edition, 2021.
\newblock URL: \url{https://doi.org/10.1007/978-3-030-80650-7}.

\bibitem{Shen_Lectures_Finsler}
Z.~Shen.
\newblock {\em {Lectures on Finsler Geometry}}.
\newblock World Scientific, 2001.

\bibitem{SturmKarl-Theodor2006OtgoI}
K.-T. Sturm.
\newblock {On the Geometry of Metric Measure Spaces, I}.
\newblock {\em Acta Mathematica}, 196(1):65--131, 2006.

\bibitem{STURMKarl-Theodor2006Otgo}
K.-T. Sturm.
\newblock {On the Geometry of Metric Measure Spaces. II}.
\newblock {\em Acta Mathematica}, 196(1):133--177, 2006.

\bibitem{ZhangRongkai2026Rigidity}
R.~Zhang.
\newblock {Rigidity of the {Borell--Brascamp--Lieb} Inequality on Weighted Riemannian Manifolds}.
\newblock {\em arXiv preprint arXiv:2604.00562}, 2026.
\newblock \href {https://arxiv.org/abs/2604.00562} {\path{arXiv:2604.00562}}, \href {https://doi.org/10.48550/arXiv.2604.00562} {\path{doi:10.48550/arXiv.2604.00562}}.

\end{thebibliography}

\end{document}